\pdfoutput=1
\documentclass{siamart250211}

\usepackage{amsfonts}
\usepackage{amsmath}
\usepackage{amssymb}
\usepackage{nicefrac}
\usepackage{graphicx}
\usepackage[caption=false]{subfig}
\usepackage{epstopdf}
\usepackage{algorithmic}
\ifpdf
  \DeclareGraphicsExtensions{.eps,.pdf,.png,.jpg}
\else
  \DeclareGraphicsExtensions{.eps}
\fi

\newsiamremark{remark}{Remark}
\crefname{remark}{Remark}{Remarks}
\newsiamremark{assumption}{Assumption}
\crefname{assumption}{Assumption}{Assumptions}
\newsiamremark{hypothesis}{Hypothesis}
\crefname{hypothesis}{Hypothesis}{Hypotheses}
\newsiamthm{claim}{Claim}
\newsiamthm{conjecture}{Conjecture}
\crefname{claim}{Claim}{Claims}
\crefname{conjecture}{Conjecture}{Conjectures}
\newsiamthm{attempt}{Attempt}

\usepackage{amsopn}

\usepackage[]{hyperref}
\usepackage[capitalize]{cleveref}

\providecommand{\vertiii}[1]{{\left\vert\kern-0.25ex\left\vert\kern-0.25ex\left\vert #1
\right\vert\kern-0.25ex\right\vert\kern-0.25ex\right\vert}}

\usepackage{tikz}
\usepackage{tikz-3dplot}
\usetikzlibrary{fpu,positioning,shapes,arrows,calc, arrows.meta, patterns, intersections, decorations.pathreplacing,calligraphy}
\usetikzlibrary{shapes,arrows,positioning,fit,calc,spy, colorbrewer}

\usepackage{pgfplots}
\usepgfplotslibrary{colorbrewer,groupplots}

\pgfplotsset{
cycle list/Set1-5,
cycle multiindex* list={
mark list*\nextlist
Set1-5\nextlist
},
}

\usepackage{booktabs}

\usepackage{graphics}

\usepackage{rotating}
\usepackage{mathtools}

\providecommand{\Wh}[1]{\hyperlink{def:Wh}{{W}_h^{#1}}}

\providecommand{\bi}[1]{\hyperlink{def:bi}{b_{i}}}

\providecommand{\ThnG}[1]{\hyperref[eq:new_st_isoparam_regions]{\mathcal{T}_{h,#1}^{\Gamma}}}

\providecommand{\Qhn}{\hyperlink{def:Oh}{Q_{h}^n}}

\newcommand{\R}{\mathbb{R}}
\newcommand{\Om}{\Omega}
\newcommand{\Omh}{\Omega^{h}}
\newcommand{\Qh}{Q^{h}}
\renewcommand{\Qhn}{Q^{h,n}}
\newcommand{\EQ}{E(Q^{h})}
\newcommand{\EQn}{E(Q^{h,n})}
\newcommand{\dsQ}{\partial_s Q^{h}}
\renewcommand{\Wh}{W_h}
\newcommand{\bU}{\mathbf U}
\newcommand{\bV}{\mathbf V}
\newcommand{\bW}{\mathbf W}
\newcommand{\bE}{\mathbf E}
\newcommand{\bF}{\mathbf F}
\newcommand{\bu}{\mathbf u}
\newcommand{\bv}{\mathbf v}
\newcommand{\bw}{\mathbf w}
\newcommand{\bn}{\mathbf n}
\newcommand{\Dt}{D_t}
\newcommand{\Dth}{D_t^{h}}
\newcommand{\Ah}{A^{h}}
\newcommand{\Lh}{L^{h}}
\newcommand{\Osw}{\Pi^{\mathrm{Osw}}}
\newcommand{\Oswn}{\Pi^{\mathrm{Osw},n}}
\newcommand{\Pkt}{\Pi^{k_t}}
\newcommand{\Pktn}{\Pi^{k_t,n}}
\newcommand{\gN}{\gamma_N}
\newcommand{\tnorm}[1]{|\!|\!|#1|\!|\!|}
\newcommand{\jnorm}[1]{\|[#1]\|}
\newcommand{\dive}{\operatorname{div}}
\newcommand{\jump}[1]{[#1]}
\DeclareMathOperator{\grad}{\nabla}
\AddToHook{env/itemize/begin}{%
  \setlength{\leftmargini}{1.9em}%
  \setlength{\labelsep}{0.25em}%
}
\AddToHook{cmd/normalsize/after}{%
  \setlength{\abovedisplayskip}{7pt plus 2pt minus 3pt}%
  \setlength{\belowdisplayskip}{\abovedisplayskip}%
  \setlength{\belowdisplayshortskip}{4pt plus 2pt minus 2pt}%
}
\AddToHook{begindocument/end}{\normalsize}
\AtBeginDocument{\let\sumdefault\sum\renewcommand{\sum}{\sumdefault\nolimits}}

\title{Unfitted space-time methods for the first-order wave system on moving domains}
\author{Erik Burman\thanks{Department of Mathematics, University College London, London, UK.}
\and Stefan Frei\thanks{Department of Mathematics and Statistics, University of Konstanz,
  Konstanz, Germany.}
\and Fabian Heimann\footnotemark[1]
\and Jan Reichle\footnotemark[2]}
\headers{Unfitted space-time methods for the first-order wave system}{E. Burman, S. Frei, F. Heimann, J. Reichle}

\begin{document}
\maketitle

\begin{abstract}
We present and analyse an unfitted space-time finite element method for the
first-order (velocity/density) form of the acoustic wave equation on a moving domain,
with the boundary condition imposed weakly by a Nitsche-type upwind flux term. The method
combines continuous Galerkin finite elements of order $k_s$ in space with discontinuous Galerkin elements of order $k_t$
in time on a fixed background mesh using a direct space-time ghost penalty. We show
stability and a priori error estimates for a spatially piecewise linear geometry
resulting in error estimates of order $h^{\min(k_s,k_t)+1/2}$ plus the
boundary approximation error. Numerical experiments in two and three space dimensions
confirm the orders in the piecewise linear setting and show higher-order convergence
using either a boundary value correction or an isoparametric space-time geometry.
Finally, we illustrate the capability of the approach by computing the
scattering of sound at a moving submarine.
\end{abstract}



\section{Introduction}\label{sec:intro}
Wave propagation in a fluid that occupies a moving domain arises whenever an acoustic
medium is enclosed by, or bounded by, a moving structure: fluid in a moving container,
sound radiated by vibrating or moving bodies, or underwater sound below a moving free
surface. To our knowledge, this article presents the first rigorous space-time error analysis for an Eulerian formulation of the wave equation on a moving domain.

Linearising the barotropic Euler equations around a rigid body motion of the
fluid leads to a first-order system for the velocity and density perturbations
$\bU=(\bu,\rho)$ of the form $\Dt\bU+A\bU=\bF$, where $\Dt=\partial_t+\bw\cdot\grad$ is
the material derivative with respect to the domain velocity $\bw$ and $A$ is the
skew-symmetric coupling operator of linear acoustics. Each component solves a
convection-type equation, coupled to the other through first-order spatial derivatives.
The system is a Friedrichs system in the sense of \cite{EG06}, in which the acoustic
equations appear in exactly this form \cite{BEF10}. This class of
symmetric first-order systems also contains Maxwell's equations and linear
elasticity in velocity--stress form, which is needed for instance in fully Eulerian fluid-structure interaction~\cite{Dunne2006, BurmanFernandezFrei2020, FreiKnokeSteinbachWenskeWick2026}.

For the scalar transport equation on moving domains, an unfitted
space-time method was proposed and analysed in~\cite{BH}. We use a similar
discretisation for the wave system: continuous Galerkin (CG) finite
elements in space on a fixed background mesh, discontinuous Galerkin (DG) elements in
time, an upwind coupling of the time slabs, and the direct space-time ghost penalty with
the scaling $h^{-1}$ suited to first-order operators. As in \cite{BH}, the ghost penalty
acts on all facets of the active mesh and plays a double role: it stabilises the small
cut elements and, as a fluctuation penalty in the spirit of the continuous interior
penalty method \cite{Bur05,BE07}, it stabilises the CG discretisation of the first-order
operator.
In comparison to the transport problem with a co-moving boundary~\cite{BH}, a
boundary condition is required, here a Dirichlet condition on the density $\rho$. We impose it weakly using a Nitsche-type upwind flux
with an $O(1)$ penalty parameter.

A notable difference to the analysis of the transport case is that
derivative control in the stability norm cannot be obtained by testing with the
discrete material derivative as in \cite{BH}, since the coupling operator produces a
cross term that is not absorbable; instead we test with the Oswald-projected discrete
\emph{residual}.
The resulting a priori
bound of order $h^{k+1/2}$, $k=\min(k_s,k_t)$, is the classical rate for this class of
methods, which is sharp on general meshes, see \cite{Pet91}.
In the numerical results on structured meshes, we observe convergence of order $k+1$.
This has been proven in~\cite{CDGQ10} for a scalar transport--reaction equation on a
fixed domain for suitably flow-aligned meshes.

The analysis is carried out on the discrete geometry used in the computation, a
spatially piecewise linear (P1) level set approximation, rather than on the exact
domain. This affects the method in two places. First, integration by parts on the
discrete space-time domain produces additional boundary terms, which we control in the
stability analysis. Second, the boundary datum has to be provided on the discrete
boundary, and its approximation error enters the error estimate (\Cref{ass:datum}). The
physical datum at the closest point of the exact boundary yields the optimal rate for
linear elements. For higher order one can either improve the datum by a boundary value
correction~\cite{BrambleDupontThomee1972,BHL18}, or improve the geometry by the
isoparametric space-time mapping of \cite{HLP23}, which approximates the exact boundary
provably to higher order~\cite{HL25}, so that the physical datum suffices. Both are
studied numerically. Our analysis also covers the case of an exactly resolved geometry,
where both effects vanish and the a priori bound holds for all orders without any
assumption on or correction of the boundary datum (\Cref{rem:exactgeom}).

The paper is organised as follows. \Cref{sec:cont} introduces the continuous problem,
\Cref{sec:disc} the discrete method. In \Cref{sec:stab} we conduct the stability analysis, which forms the basis of the error analysis in \Cref{sec:error}. \Cref{sec:num} presents numerical
experiments in two and three space dimensions. We conclude in \Cref{sec:open}.
A Lean~4 formalisation of the analysis, which takes the trace, inverse, ghost penalty and interpolation estimates as assumptions, is available at \url{https://github.com/fabianheimann/st_wave_release}.

\subsection{Related methods in the literature}\label{sec:literature}

\emph{Unfitted methods for the wave equation.} On fixed domains, cut finite element
methods for the wave equation in second-order form were developed in \cite{SK16,SK19},
extended to elastic
waves in \cite{SLK20}, and combined with a discrete extension operator and lumped-mass
leap-frog time stepping in \cite{BHL22}.
Unfitted hybrid high-order methods were studied in
\cite{BDE22}. In first-order form, cut DG and cut cell methods with domain-of-dependence
or state-redistribution stabilisation have been developed for linear advection and
the acoustic system \cite{EMNS20,FKZ24,BEGM26}, with stability, and for
advection, also error estimates. We know of no unfitted method for
either form of the wave equation on moving domains.

\emph{Unfitted methods on moving domains.} We
distinguish time-stepping and space-time methods. Time-stepping methods
based on a discrete extension, known as Eulerian time stepping, were analysed for
convection--diffusion on moving domains in \cite{LO19}, with
higher order variants in \cite{LL22}, and for the Stokes problem in
\cite{vWRL22,BFM22}; coupled problems were considered in \cite{vWR23, FreiKnokeSteinbachWenskeWick2026}. Space-time
unfitted methods for parabolic and convection--diffusion problems on moving domains were
studied in \cite{HLP23} and, with a discretisation error
analysis on isoparametric space-time meshes, in \cite{HLP_IMA}. For PDEs on evolving
surfaces see \cite{OR14}. In the works \cite{HLZ16,Zahedi17,BDV23,AB22,MZ24} a quadrature rule is applied in time, such that a time-stepping scheme results.
All these studies use norms of parabolic energy type.
While the stability norm for the transport problem in~\cite{BH} controls the physical
material derivative, our stability norm controls the full residual of the wave system.
The direct space-time ghost penalty goes back to
\cite{Preuss18,HLP23,Burman10}. For the unfitted
framework in general we refer to \cite{BCHLM15,BHLZ25}.

\emph{Alternative approaches.}
For problems without topology changes, fitted moving meshes and arbitrary
Lagrangian--Eulerian methods \cite{Hirt74,TBL92,BKN13} are the classical alternatives to unfitted methods. Within unfitted methods, the shifted boundary method
\cite{MS18} replaces the
boundary condition by corrected data on a surrogate boundary and is closely related to
the treatment of the boundary datum in \Cref{sec:datum}. The method has been applied to the first-order wave system in~\cite{SMSR18}, but without an error analysis. Aggregated finite elements
\cite{BVM18,BNV22} are an alternative to the ghost penalty.

\section{Continuous problem}\label{sec:cont}

We first introduce the model under consideration.

\subsection{First-order system and boundary conditions}
Let $\Om(t)\subset\R^d$, $d\in\{2,3\}$, $t\in[0,T]$, be a family of bounded Lipschitz
domains transported by a velocity field $\bw$, and let
$Q:=\bigcup_{t\in[0,T]}\Om(t)\times\{t\}$. For $\bU=(\bu,\rho)$ with $\bu:Q\to\R^d$,
$\rho:Q\to\R$ and the material derivative
$\Dt:=\partial_t+\bw\cdot\grad$ we consider the system of equations
\begin{equation}
\Dt\bu+\grad\rho=\mathbf f, \qquad \Dt\rho+\dive\bu=g \quad\text{in } Q,
\end{equation}
with initial conditions $\bu(\cdot,0)=\bu_0$, $\rho(\cdot,0) = \rho_0$ on $\Om(0)$ and the boundary condition
\begin{equation}\label{eq:bc}
  \rho = \rho_D \quad\text{on } \partial\Om(t),\ t\in(0,T].
\end{equation}
In matrix-vector notation, the system can be written as
\begin{equation}\label{eq:sys}
  \Dt\bU + A\bU = \bF \quad\text{in } Q, \quad \text{where }
  A\bU := \begin{pmatrix}\grad\rho\\ \dive\bu\end{pmatrix},
\end{equation}
and $\bF=(\mathbf f,g)$,
together with the initial data.
We write $L:=\Dt+A$ for the full operator. In the chosen scaling, the sound speed
is normalized to one, $\bu$ is the velocity perturbation on top of the rigid motion $\bw$, and $\rho$
is the density perturbation, which is proportional to the pressure perturbation.
For a spatially constant velocity $\bw$, eliminating $\bu$ shows that $\rho$ solves
the convected wave equation $\Dt^2\rho-\Delta\rho=\Dt g-\dive\mathbf f$, of which
\eqref{eq:bc} is the Dirichlet condition.
Physically, \eqref{eq:bc} with $\rho_D=0$ is the
pressure-release condition at an interface with a medium of negligible impedance, e.g.\
the free surface of a liquid. Alternatively, the wall condition $\bu\cdot\bn=\bu_D\cdot\bn$ for a rigid
impermeable boundary might be considered.
We present the analysis for
\eqref{eq:bc} and comment on the wall condition in \cref{rem:wall}.

\begin{assumption}[Velocity field and geometry]\label[assumption]{ass:geom}
We assume that $\bw\in W^{1,\infty}$ on a neighbourhood of $\bar Q$, $\partial\Om(t)$ moves with $\bw$,
and $\Om(t)=\{\phi(\cdot,t)<0\}$ with a level set function $\phi\in C^2(U_\Gamma)$ on a
neighbourhood $U_\Gamma$ of $\{\phi=0\}$, which is non-degenerate there,
$|\grad\phi|\ge c_\phi>0$ on $U_\Gamma$, cf.\ \cite[Ass.~2.2]{BH}.
\end{assumption}
Note that we do not restrict ourselves to domains $\Omega(t)$ with volume conservation ($\dive\bw=0$) to keep the analysis general.

\begin{lemma}[Energy identity]\label{lem:energy}
Let $\bU$ be a smooth solution of \eqref{eq:sys} with $\rho_D=0$. Then
\begin{equation}\label{eq:energy}
  \tfrac12\frac{d}{dt}\|\bU\|^2_{\Om(t)} = (\bF,\bU)_{\Om(t)} + \tfrac12(\dive\bw\,\bU,\bU)_{\Om(t)} ,
\end{equation}
and in particular $\|\bU(T)\|_{\Om(T)}\le e^{|\dive\bw|_\infty T/2}\big(\|\bU_0\|_{\Om(0)}+\int_0^T \|\bF\|_{\Omega(t)} \,\text{d}t \big)$.
\end{lemma}
\begin{proof}
By Reynolds' transport theorem with $\partial\Om(t)$ moving with $\bw$,
\[
  \frac{d}{dt}\|\bU\|^2_{\Om(t)}=2(\partial_t\bU,\bU)_{\Om(t)}+\int_{\partial\Om(t)}|\bU|^2\,\bw\cdot\bn\,ds
  =2(\Dt\bU,\bU)_{\Om(t)}+(\dive\bw\,\bU,\bU)_{\Om(t)},
\]
where we used $\int_{\Om}\bU\cdot(\bw\cdot\grad)\bU=\tfrac12\int_{\partial\Om}|\bU|^2\bw\cdot\bn-\tfrac12\int_\Om\dive\bw\,|\bU|^2$.
Integration by parts gives $(A\bU,\bU)_{\Om(t)}=\int_{\partial\Om(t)}\rho\,\bu\cdot\bn\,ds=0$
because $\rho=0$ on $\partial\Om(t)$. Using \eqref{eq:sys} yields \eqref{eq:energy}.
To prove the bound, let $E_\varepsilon(t):=(\|\bU\|_{\Om(t)}^2+\varepsilon^2)^{1/2}$ for $\varepsilon>0$.
Applying the Cauchy--Schwarz inequality in \eqref{eq:energy} and dividing by $E_\varepsilon(t)$ gives
\begin{align*}
  \frac{d}{dt}E_\varepsilon(t)
  &\le \|\bF\|_{\Om(t)}\frac{\|\bU\|_{\Om(t)}}{E_\varepsilon(t)}
  + \tfrac12|\dive\bw|_\infty\frac{\|\bU\|_{\Om(t)}^2}{E_\varepsilon(t)} \\
  &\le \|\bF\|_{\Om(t)}+\tfrac12|\dive\bw|_\infty E_\varepsilon(t).
\end{align*}
Applying Gronwall's lemma and then letting $\varepsilon\to0$ yields the bound.
\end{proof}

\section{Discrete method}\label{sec:disc}
Next, we introduce the discretisation and the discrete variational formulation.

\subsection{Discrete geometry and spaces}
Let $\tilde\Om$ be a fixed polygonal background domain with $\tilde\Om\supset\Om(t)$ for all $t\in [0,T]$, and let $\{\mathcal T_h\}_h$ be a family of quasi-uniform, shape regular
simplicial meshes of $\tilde\Om$ with mesh size $h$.
For time discretisation, we introduce the time slices $I_n=(t_{n-1},t_n]$, $n=1,\dots,N$, of
width $\Delta t$. The exact level set $\phi$ is interpolated by the spatially piecewise
linear interpolation $\phi^{\mathrm{lin}}$ of a temporally piecewise polynomial
approximation of order $q_t\ge1$, which is continuous in time, see also~\cite{BH}. Let
$U^h_\Gamma$ be the union of the space-time prisms $T\times I_n$ that intersect the
lateral boundary $\dsQ$ defined below. We assume $h$ and $\Delta t$ small enough that
$U^h_\Gamma\subset U_\Gamma$ (cf.\ \cite[Sec.~2.2]{BH}). We require
\begin{equation}\label{eq:lsetacc}
  \|\phi-\phi^{\mathrm{lin}}\|_{\infty,U^h_\Gamma}\lesssim h^2+\Delta t^{2},\qquad
  \|\grad_{x,t}(\phi-\phi^{\mathrm{lin}})\|_{\infty,U^h_\Gamma}\lesssim h+\Delta t,
\end{equation}
where $\grad_{x,t}$ is the space-time gradient, taken elementwise for $\phi^{\mathrm{lin}}$.
These are the standard interpolation bounds on the prisms contained in $U_\Gamma$, where
$\phi\in C^2$, see \cite{BH,HL25}.
The discrete domains are defined as $\Omh(t):=\{\phi^{\mathrm{lin}}(\cdot,t)<0\}$,
$\Qhn:=\bigcup_{t\in I_n}\Omh(t)\times\{t\}$, $\Qh:=\bigcup_n\Qhn$, and the element
extensions
\[
\EQn:=\bigcup\{T\times I_n\mid (T\times I_n)\cap\Qhn\neq\emptyset\},\qquad
\EQ:=\bigcup\nolimits_n\EQn.
\]
By $\mathcal F^n$ we denote the set of interior facets $F=T_1\cap T_2$
with two elements $T_1\times I_n,T_2\times I_n\subseteq\EQn$ and by $\omega_F=T_1\cup T_2$ the facet patch.
Let $\bn$ be the outward unit normal of $\Omh(t)$, and
$\dsQ:=\bigcup_t\partial\Omh(t)\times\{t\}$ the lateral boundary, with the norm
$\|v\|^2_{\dsQ}:=\int_0^T\int_{\partial\Omh(t)}v^2\,ds\,dt$.
Throughout we assume that $U$ is sufficiently large, such that $\EQ\subseteq U$.

For polynomial degrees $k=(k_s,k_t)$ with $k_s,k_t\ge1$ let $V_h^{k_s}\subset H^1(\tilde\Om)$ be the
continuous and $V_{DG}^{k_s}\subset L^2(\tilde\Om)$ the discontinuous piecewise
polynomial spaces of degree $k_s$ on $\tilde{\Omega}$. Moreover, let $W_h^{n,k}:=V_h^{k_s}\otimes P^{k_t}(I_n)$ and
$W_{DG}^{n,k}:=V_{DG}^{k_s}\otimes P^{k_t}(I_n)$ the corresponding space-time spaces, and
\[W^n_{\mathrm{cut}}:=\{v|_{\EQn}\mid v\in W_h^{n,k}\} \text{ and } W^n_{\mathrm{cut}, DG}:=\{v|_{\EQn}\mid v\in W_{DG}^{n,k}\}
\]
their restriction to $\EQn$, i.e.\ the degrees of freedom of elements outside $\EQn$ are
deactivated while those on the boundary of $\EQn$ remain free; in particular no zero
trace is imposed.
 Finally, the
scalar DG-in-time space and the discrete spaces, which will be used for $\bU=(\bu,\rho)$ are defined as
\begin{gather}
  W_h^{\mathrm{sc}}:=\{v\in L^2(\EQ)\mid v|_{\EQn}\in W^n_{\mathrm{cut}}\ \forall n\},\quad
  \Wh := \big(W_h^{\mathrm{sc}}\big)^{d}\times W_h^{\mathrm{sc}},\\
  W_{h,DG}^{\mathrm{sc}}:=\{v\in L^2(\EQ)\mid v|_{\EQn}\in W^n_{\mathrm{cut},DG}\,\forall n\},
  W_{h,DG} := \big(W_{h,DG}^{\mathrm{sc}}\big)^{d}\times W_{h,DG}^{\mathrm{sc}},\notag
\end{gather}
with equal order $k$ in all components. Norms of vector valued functions are understood
componentwise. For $\bV\in\Wh$ we write $\bV_\pm^n:=\lim_{s\searrow t_n}$, resp.\
$\lim_{s\nearrow t_n}$, of $\bV(\cdot,s)$ and $\jump{\bV}^n:=\bV_+^n-\bV_-^n$ on
$\Omh(t_n)$, which is well defined since $\phi^{\mathrm{lin}}$ is continuous in time.

\subsection{Bilinear forms and discrete problem}
We define the bilinear form $B_h$, the nonsymmetric Nitsche term $N_h$ with a
parameter $\gN>0$, and the right-hand side $f_h$, with the convention $\jump{\bU}^0:=\bU_+^0$, by
\begin{gather}
  B_h(\bU,\bV) := (L\bU,\bV)_{\Qh}
   + \sum_{n=0}^{N-1}(\jump{\bU}^n,\bV_+^n)_{\Omh(t_n)}
   + N_h(\bU,\bV), \label{eq:Bh}\\
  N_h(\bU,\bV) := -(\rho,\bv\cdot\bn)_{\dsQ} + \gN(\rho,q)_{\dsQ}, \label{eq:Nh}\\
  f_h(\bV) := (\bF^e,\bV)_{\Qh} + (\bU_0^e,\bV_+^0)_{\Omh(t_0)}
   - (\rho_D^h,\bv\cdot\bn)_{\dsQ} + \gN(\rho_D^h,q)_{\dsQ}. \label{eq:fh}
\end{gather}
$N_h$ is the weak imposition of \eqref{eq:bc} by means of Nitsche's method with an $O(1)$ penalty, the
scaling appropriate for a first-order operator.
The boundary datum $\rho_D^h$ will be discussed in the next subsection. Moreover, we use a direct version of the space-time ghost penalty~\cite{Preuss18} with the scaling $j=-1$, applied componentwise on all facets of $\mathcal F^n$,
\begin{equation}\label{eq:J}
  J := \sum_{n=1}^N j_h^n,\qquad
  j_h^n(\bU,\bV):=\sum_{F\in\mathcal F^n}\int_{I_n}\!\int_{\omega_F}\!
  \gamma_J h^{-1}\,\jump{\bU}_{\omega_F}\cdot\jump{\bV}_{\omega_F}\,dx\,dt ,
\end{equation}
where $\jump{\bU}_{\omega_F}|_{T_i}:=\bU-E^p(\bU|_{T_{3-i}})$ with the polynomial
extension $E^p$. The parameter $\gamma_J>0$ is fixed independently of $h$ and $\Delta t$.
The ghost penalty acts on all facets of $\EQn$, not only
near the boundary, because it also stabilises the CG discretisation of the first-order
operator. The discrete problem reads: find $\bU_h\in\Wh$ such that
\begin{equation}\label{eq:disc}
  B_h(\bU_h,\bV_h) + J(\bU_h,\bV_h) = f_h(\bV_h)\qquad\forall\,\bV_h\in\Wh .
\end{equation}

\begin{lemma}[Skew-symmetry]\label{lem:skew}
For $\bU,\bV\in H^1(\Omh(t))^{d+1}\cup \Wh$ and every $t$,
\begin{equation}\label{eq:ibp}
  (A\bU,\bV)_{\Omh(t)} = -(\bU,A\bV)_{\Omh(t)} + \int_{\partial\Omh(t)} \big(\rho\,\bv\cdot\bn + (\bu\cdot\bn)\,q\big)\,ds .
\end{equation}
In particular, we have
\begin{equation}\label{eq:AUU}
  (A\bU,\bU)_{\Omh(t)}=\int_{\partial\Omh(t)}\rho\,\bu\cdot\bn\,ds
  \quad \text{and} \quad (A\bU,\bU)_{\Qh}+N_h(U,U)=\gN\|\rho\|_{\dsQ}^2.
\end{equation}
\end{lemma}
\begin{proof}
The divergence theorem applied to $\rho\bv$ and $q\bu$ yields
\[
  (\grad\rho,\bv)=-(\rho,\dive\bv)+\int\rho\,\bv\cdot\bn,\qquad
  (\dive\bu,q)=-(\bu,\grad q)+\int(\bu\cdot\bn)q,
\]
and adding both gives \eqref{eq:ibp}.
For $\bU,\bV\in\Wh$ the identity holds since spatial continuity ensures cancellation of elementwise boundary terms on interior facets.
Both identities in~\eqref{eq:AUU} are direct consequences.
\end{proof}

\begin{remark}[Wall condition]\label[remark]{rem:wall}
The alternative boundary condition $\bu\cdot\bn=\bu_D\cdot\bn$ can be imposed by the Nitsche term
$N_h^{\bn}(\bU,\bV):=\gN(\bu\cdot\bn,\bv\cdot\bn)_{\dsQ}-(\bu\cdot\bn,q)_{\dsQ}$. By \cref{lem:skew}, diagonal testing in $N_h^{\bn}(\bU,\bU)$ cancels the boundary term
$\int\rho\,\bu\cdot\bn$ and we obtain $(A\bU,\bU)_{\Qh}+N_h^{\bn}(\bU,\bU)=\gN\|\bu\cdot\bn\|^2_{\dsQ}$. The stability analysis
below carries over with $\|\rho\|_{\dsQ}$ replaced by $\|\bu\cdot\bn\|_{\dsQ}$, provided that the function $\bu_D \cdot \bn$ can be approximated sufficiently well on the discrete boundary $\dsQ$.
\end{remark}

\subsection{Extended solution and the boundary datum}\label{sec:datum}
Since the discrete geometry $\Omh(t)$ differs from $\Om(t)$ by $O(h^2)$, we use an extended solution as in \cite[Ass.~2.4]{BH}.

By the Stein extension theorem~\cite[Chapter VI, Theorem 6]{stein1970singular}, every
$\bU\in H^r(Q)$, $r\in\mathbb{N}$, on the Lipschitz space-time domain $Q$ admits an
extension $\bU^e\in H^r(U)$ with $\bU^e|_Q=\bU$ and
$\|\bU^e\|_{H^r(U)}\lesssim\|\bU\|_{H^r(Q)}$. Here $U$ contains the neighbourhood
$U_\delta(Q):=\{(x,t)\mid \operatorname{dist}(x,\Om(t))<\delta\}$ for some fixed
$\delta>0$. The extended data in \eqref{eq:fh} are $\bF^e:=L\bU^e$ and
$\bU_0^e:=\bU^e(\cdot,0)$.

\begin{assumption}[Boundary datum]\label[assumption]{ass:datum}
The datum $\rho_D^h$ used on the discrete boundary in \eqref{eq:fh} satisfies, for
some $m\ge1$ and a constant $C_D$ independent of $h$ and $\Delta t$,
\begin{equation}\label{eq:assdatum}
  \|\rho^e-\rho_D^h\|_{\dsQ}\le C_D\,h^{m},
\end{equation}
where $\dsQ$ denotes the lateral boundary of the discrete space-time domain. The trace $\rho_D^h:=\rho^e|_{\partial\Omh(t)}$ satisfies
\eqref{eq:assdatum} with $C_D=0$.
\end{assumption}

The critical part of the assumption is the datum, as in practice a suitable extension $\rho^e$ might not be known.
We mention three ways to circumvent this problem. For each point $x\in\partial\Omh(t)$ we denote its closest point $\partial\Om(t)$ by $\pi(x)$ and assume that the distance is bounded by ${\cal O}(h^2)$:
\begin{itemize}
\item[(i)] For
$k_s=k_t=1$ we can use the datum $\rho_D(\pi(x))$ instead of $\rho^e$, which commits an error $O(h^2)$ on the boundary and leads to an error of order ${\cal O}(h^{3/2})$ in the energy norm, which is the optimal rate for $k=1$
(see below \cref{rem:physbc}).
\item[(ii)] A boundary value correction in the sense of \cite{BHL18,SMSR18} can be used by defining
$\rho_D^h(x):=\rho_D(\pi(x))-(\pi(x)-x)\cdot\grad\rho_h(x)$, which is solution dependent.
Its Taylor remainder is ${\cal O}(h^4)$, but the term $(\pi(x)-x)\cdot\grad(\rho_h)$ leads to a modification of the bilinear form and requires a separate
stability argument, cf.\ \cref{rem:physbc}.
\item[(iii)] An isoparametric geometry approximation can be used as in \cite{HLP23}. The error analysis for this method applied to the problem under consideration
is, however, out of the scope of the present paper.
\end{itemize}
All three options, as well as the use of the trace $\rho^e|_{\partial\Omh(t)}$ of the extended solution,
will be compared numerically in \Cref{sec:num:disc}, where the extension $\rho^e$
is available from the analytical solution.

\section{Stability}\label{sec:stab}
Next we derive stability estimates which will be the basis for the following error analysis.
We introduce the following norms and seminorms.
\begin{align}
  \jnorm{\bU}^2 &:= \sum_{n=1}^{N-1}\|\jump{\bU}^n\|^2_{\Omh(t_n)} + \|\bU_+^0\|^2_{\Omh(0)} + \|\bU_-^N\|^2_{\Omh(T)}, \\
  \tnorm{\bU}^2 &:= h\|L\bU\|^2_{\Qh} + \|\bU\|^2_{\Qh} + \jnorm{\bU}^2 + \gN\|\rho\|^2_{\dsQ}, \label{eq:tnorm}\\
  \tnorm{\bU}_j^2 &:= \tnorm{\bU}^2 + J(\bU,\bU),\qquad \|\bU\|_J^2 := J(\bU,\bU), \\
  \tnorm{\bU}_*^2 &:= \tnorm{\bU}^2 + h^{-1}\|\bU\|^2_{\EQ} + h\|\grad\bU\|^2_{\EQ} + \sum_{n=1}^N\|\bU_-^n\|^2_{\Omh(t_n)} .\label{eq:starnorm}
\end{align}
The norm $\tnorm{\cdot}_*$ and the trace and continuity estimates below are used for
$\bU\in\Wh$ and for functions with $\bU|_{\EQn}\in H^1(\EQn)^{d+1}$ for all $n$; we write
$\mathcal H^1_E$ for the latter space, which contains $\Wh$ and the restriction of $\bU^e$.

\begin{assumption}[Relation between mesh and time step sizes]\label[assumption]{ass:ref}
We assume that $h\simeq\Delta t$, i.e. there exist $c_\Delta \ge 1$ such that $c_\Delta^{-1}h\le\Delta t\le c_\Delta h$.
\end{assumption}

\subsection{Projection operators}
We introduce the temporal $L^2$ projection $\Pkt$.

\begin{definition} Let $V \in \{V^{k_s}_h ,V^{k_s}_{DG}\}$.
Define $\Pktn\colon V \otimes L^2(I_n) \to V \otimes P^{k_t}(I_n)$ as the $L^2$-projection at every point in space.
For arguments $u \in L^2([0,T]; V)$, the operator $\Pkt$ yields a discrete function $\Pkt u \in \Wh$ or $\Pkt u \in W_{h,DG}$ defined by
\begin{equation}
	(\Pkt u)|_{Q^{h,n}} := \Pktn (u|_{Q^{h,n}} )\qquad \forall n.
\end{equation}
\end{definition}

\begin{lemma}[$L^2$ projection in time]\label{lem:Pkt}
Let $k_t\ge1$. Then for $u\in V_{DG}^{k_s}\otimes H^1(I_n)$
\begin{equation}\label{eq:Pktstab}
  \begin{aligned}
    \|\Pktn u\|_{\EQn} &\lesssim \|u\|_{\EQn},\qquad
    \|\partial_t\Pktn u\|_{\EQn}\lesssim\|\partial_t u\|_{\EQn},\\
    \grad(\Pktn u) &= \Pkt(\grad u),
  \end{aligned}
\end{equation}
and for $\varphi\in C^\infty([0,T])$ and $u\in W^{n,k}_{DG}$ (discrete commutator property)
\begin{equation}\label{eq:commutator}
\begin{aligned}
  \|\varphi u-\Pktn(\varphi u)\|_{\EQn}&\le C(\varphi)\,\Delta t\,\|u\|_{\EQn},\\
  \|\partial_t(\varphi u-\Pktn(\varphi u))\|_{\EQn}&\le C(\varphi)\,\Delta t\,\big(\|\partial_t u\|_{\EQn}+\|u\|_{\EQn}\big),
\end{aligned}
\end{equation}
with $C(\varphi)$ depending on $\|\varphi'\|_{\infty,I_n}$ and $\|\varphi''\|_{\infty,I_n}$.
\end{lemma}
\begin{proof}
The properties in \eqref{eq:Pktstab} follow from \cite[Lemma 3.4]{BH}.
For \eqref{eq:commutator}, we apply
the one-dimensional argument of \cite[Lemma 3.5]{BH} for almost every fixed $x$,
where $u(x,\cdot)\in P^{k_t}(I_n)$, and integrate over the spatial domain of the slab.
\end{proof}

\begin{lemma}[Oswald operator]\label{lem:osw}
For each $I_n$, there exists an operator\\
$\Oswn\colon V^{k_s}_{DG} \otimes L^2(I_n) \to V^{k_s}_h \otimes L^2(I_n)$ such that
\begin{equation}\label{eq:osw}
  \|\bW-\Oswn\bW\|^2_{\EQn}\lesssim\int_{I_n}\sum_{F\in\mathcal F^n}h_F\|\jump{\bW}\|^2_F\,dt
  \lesssim h\,j_h^n(\bW,\bW).
\end{equation}
\end{lemma}
\begin{proof}
The first inequality is the classical averaging estimate \cite{KarakashianPascal03}, applied
at every time and integrated, cf.\ \cite[Lemma 3.7]{BH}. For the second, fix $F=T_1\cap T_2$
and write $\bW_i:=\bW|_{T_i}$. By the trace inequality for polynomials on $T_1$,
$h_F\|\bW_1-\bW_2\|^2_F\lesssim\|E^p(\bW_1-\bW_2)\|^2_{T_1}=\|\jump{\bW}_{\omega_F}\|^2_{T_1}$,
and $\gamma_J h^{-1}\int_{I_n}\|\jump{\bW}_{\omega_F}\|^2_{T_1}\le j_F^n(\bW,\bW)$, which gives the
claim after multiplication by $h$ and summation over $F$.
\end{proof}

\begin{definition}
	The interpolation operator $\Osw\colon W_{h,DG} \to \Wh$ is defined by
	\begin{equation}
		(\Osw \bW)|_{Q^{h,n}} := \Oswn (\bW|_{Q^{h,n}} ) \quad \forall n.
	\end{equation}
\end{definition}

\begin{assumption}
	We assume there exists a continuous, elementwise $P^1$ and slabwise constant approximation $\bw_1$ of
$\bw$ on $\EQn$, e.g.\ the nodal interpolant of $\bw(\cdot,t_{n-1})$, with
\begin{equation}\label{eq:discreteOperator1}
	\|\bw-\bw_1\|_{\infty,\EQ}\lesssim h^{1/2} \text{ and }
M_1:=\max_n\|\bw_1\|_{W^{1,\infty}(\EQn)}\lesssim1
\end{equation}
uniformly in $h$%
; both hold for the nodal interpolant since $\bw\in W^{1,\infty}$.
\end{assumption}

\begin{definition}[Discrete operators]\label[definition]{def:Lh}
For $\bU\in\Wh$ define
\begin{equation}
  \medmuskip=1.5mu
  \thickmuskip=1mu
  \Dth\bU := \partial_t\bU + \Osw(\bw_1\cdot\grad\bU),\,
  \Ah\bU := \Osw(A\bU),\,
  \Lh\bU := \Dth\bU + \Ah\bU \in \Wh .
\end{equation}
\end{definition}
Since $\bw_1\cdot\grad\bU$ and $A\bU=(\grad\rho,\dive\bu)$ are elementwise polynomial of
degree $k_s$ in space and $k_t$ in time, $\Osw$ needs to be applied to obtain a function in $W_h$.

\subsection{Ghost penalty estimates}
We collect auxiliary estimates related to the ghost penalty terms, starting with
the following assumption (see also \cite[Ass.~5.4]{HLP_IMA}).

\begin{assumption}[Exterior-interior mapping for the ghost penalty]\label[assumption]{ass:ex-inMGP}
Define
\[
  \Omega^{h,n}_E := \{T\in \mathcal{T}_h \mid T \times I_n \in E(Q^{h,n}) \},\qquad
  \Omega^{h,n}_F := \{T\in \mathcal{T}_h \mid (T \times I_n) \subset Q^{h,n} \}.
\]
There exists a mapping $\mathit{B} : \Omega^{h,n}_E \to \Omega^{h,n}_F$ such that:
\begin{enumerate}
    \item For each \(T \in \Omega^{h,n}_F\), the exterior preimage satisfies
    \(\#\{\mathit{B}^{-1}(T)\} \leq C\).
    \item For \(T \in \Omega^{h,n}_E \setminus \Omega^{h,n}_F\), there exists a path $\{T_i\}_{i=0}^{M}$
    with \(T_0 = T\) and \(T_M = \mathit{B}(T) \in \Omega^{h,n}_F\), across the set of facets \(\mathcal{F}_T^n\) such that \(\mathcal{F}_T^n \subseteq \mathcal{F}^n\).
    \item For each facet \(F\), let
    $N_F := \#\left\{
    T \in \Omega^{h,n}_E
    \setminus \Omega^{h,n}_F
    \mid F \in \mathcal{F}_T^n \right\}$ be the number of paths containing \(F\). Then
    \(\max_{F \in \mathcal{F}^n} N_F \leq C_F (1 + \Delta t/h)\),
    where \(C_F\) is independent of \(\Delta t\) and \(h\).
\end{enumerate}

\end{assumption}

\begin{lemma}\label{lem:gp}
Let Assumption~\ref{ass:ex-inMGP} be valid. For $\bU\in\Wh$ and $n=1,\dots,N$,
\begin{align}
  \|\bU\|^2_{\EQn} &\lesssim h\,j_h^n(\bU,\bU) + \|\bU\|^2_{\Qhn}, \label{eq:gp1}\\
  \|\bU_+^{n-1}\|^2_{\Omh(t_{n-1})} + \|\bU_-^{n}\|^2_{\Omh(t_{n})} &\lesssim \Delta t^{-1}\|\bU\|^2_{\EQn}, \label{eq:gp2}\\
  \Delta t^2\|\partial_t\bU\|^2_{\EQn} + h^2\|\grad\bU\|^2_{\EQn} &\lesssim \|\bU\|^2_{\EQn}, \label{eq:gp3}\\
  \Delta t^2 J(\partial_t\bU,\partial_t\bU) + h^2 J(\grad\bU,\grad\bU) &\lesssim J(\bU,\bU). \label{eq:gp4}
\end{align}
The constants depend on $k$, the shape regularity and quasi-uniformity constants and on
$\gamma_J^{-1}$, but not on the cut configuration.
\end{lemma}
\begin{proof}
\eqref{eq:gp1} is the basic ghost penalty estimate for the direct ghost penalty, see \cite{BH,HLP23,Preuss18}.
\eqref{eq:gp2} and \eqref{eq:gp3} are the trace inequality in time and the inverse inequalities in time and space on each full prism $T\times I_n$ of $\EQn$, on which $\bU$ is a polynomial.
\eqref{eq:gp4} is the inverse inequality applied to the jump terms~\eqref{eq:J}, which are polynomials on $\omega_F\times I_n$.
\end{proof}

We also use the following upper bound for the ghost penalty
\begin{equation}\label{eq:patch}
  \|\bW\|_J^2\lesssim h^{-1}\|\bW\|^2_{\EQ},
\end{equation}
valid for all $\bW$ with $\bW(\cdot,t)|_T\in P^{k_s}(T)^{d+1}$ for every $t$ and every
$T\times I_n\subseteq\EQn$. Note that no polynomial structure in time is required.
It follows from
$\|E^p(v|_{T'})\|_{T}\lesssim\|v\|_{T'}$ for spatial polynomials $v$, applied at every fixed
$t$ and integrated over $I_n$.

\begin{lemma}[Ghost penalty of coefficient products]\label{lem:coef}
For all $\bU\in\Wh$,
\begin{equation}\label{eq:coef}
  \medmuskip=1mu
  \thickmuskip=2mu
  h^2J(\bw_1\cdot\grad\bU,\bw_1\cdot\grad\bU)\lesssim M_1^2\big(J(\bU,\bU)+h\|\bU\|^2_{\Qh}\big),\;
  h^2J(A\bU,A\bU)\lesssim J(\bU,\bU).
\end{equation}
\end{lemma}
\begin{proof}
The first inequality follows by summation of the componentwise bounds
for $\bU$ from \cite[Lemma~3.20]{BH}.
The estimate for $A$ follows from \eqref{eq:gp4}, since $A$ has constant
coefficients and $|A\bU|\lesssim|\grad\bU|$.
\end{proof}

\begin{lemma}[Discrete residual]\label{lem:LLh}
For all $\bU\in\Wh$,
\begin{equation}\label{eq:LLh}
  h\|L\bU-\Lh\bU\|^2_{\EQ} \le C_L\big(\|\bU\|^2_{\Qh} + J(\bU,\bU)\big)\le C_L\tnorm{\bU}_j^2 .
\end{equation}
\end{lemma}
\begin{proof}
With $\bW:=\bw_1\cdot\grad\bU+A\bU$ we have
$L\bU-\Lh\bU=(\bw-\bw_1)\cdot\grad\bU+(\mathrm{Id}-\Osw)\bW$. For the first term,
\eqref{eq:discreteOperator1}, \eqref{eq:gp3} and \eqref{eq:gp1} give
\[
  h\|(\bw-\bw_1)\cdot\grad\bU\|^2_{\EQ}\lesssim h\cdot h\,\|\grad\bU\|^2_{\EQ}\lesssim\|\bU\|^2_{\EQ}
  \lesssim hJ(\bU,\bU)+\|\bU\|^2_{\Qh}.
\]
For the second, \eqref{eq:osw} and \cref{lem:coef} give
\[
  h\|(\mathrm{Id}-\Osw)\bW\|^2_{\EQ}\lesssim h^2J(\bW,\bW)\lesssim(1+M_1^2)\big(J(\bU,\bU)+h\|\bU\|^2_{\Qh}\big).
\]
\end{proof}

\subsection{Mass conserving form, geometric mismatch and trace inequality}
For the analysis below, we define the mass-conserving bilinear form
\begin{multline}\label{eq:Bmc}
  B_{mc}(\bU,\bV) := -(\bU,L\bV)_{\Qh}-(\dive\bw\,\bU,\bV)_{\Qh}\\
  - \sum_{n=1}^{N-1}(\bU_-^n,\jump{\bV}^n)_{\Omh(t_n)} + (\bU_-^N,\bV_-^N)_{\Omh(t_N)}
  + (\bu\cdot\bn,q)_{\dsQ} + \gN(\rho,q)_{\dsQ}.
\end{multline}
For the difference of the two forms, we have the following expression.
\begin{lemma}[Geometric mismatch]\label{lem:mismatch}
For all $\bU,\bV\in\mathcal H^1_E$,
\begin{equation}\label{eq:mismatchid}
  B_h(\bU,\bV)-B_{mc}(\bU,\bV)=\int_0^T\!\!\int_{\partial\Omh(t)}\beta_n\,\bU\cdot\bV\,ds\,dt,
  \qquad \beta_n:=\bw\cdot\bn-V_n^h,
\end{equation}
where $V_n^h$ is the normal velocity of $\partial\Omh(t)$, and
\begin{equation}\label{eq:mismatch}
  \|\beta_n\|_{\infty,\dsQ}\le C_{\mathrm{geo}}\,(h+\Delta t)\,\big(1+\|\bw\|_{W^{1,\infty}}\big) .
\end{equation}
Consequently
\begin{equation}
  |B_h(\bU,\bV)-B_{mc}(\bU,\bV)|
    \le C_{\mathrm{geo}}(h+\Delta t)(1+\|\bw\|_{W^{1,\infty}})\|\bU\|_{\dsQ}\|\bV\|_{\dsQ}.
\end{equation}
\end{lemma}
\begin{proof}
As in the proof of \cite[Lemma~3.17]{BH}, we get by partial integration
on $\Qhn$
\[
  \begin{aligned}
    (\Dt\bU,\bV)_{\Qhn}
    &= -(\bU,\Dt\bV)_{\Qhn}-(\dive\bw\,\bU,\bV)_{\Qhn}
    + \int_{I_n}\!\int_{\partial\Omh(t)}\beta_n\,\bU\cdot\bV\,ds\,dt\\
    &\quad + (\bU_-^n,\bV_-^n)_{\Omh(t_n)}
    -(\bU_+^{n-1},\bV_+^{n-1})_{\Omh(t_{n-1})}.
  \end{aligned}
\]
For the coupling operator $A$, \cref{lem:skew} gives at every $t$
\begin{multline*}
  (A\bU,\bV)_{\Omh(t)}-\int_{\partial\Omh(t)}\rho\,\bv\cdot\bn+\gN\int_{\partial\Omh(t)}\rho q\\
  =-(\bU,A\bV)_{\Omh(t)}+\int_{\partial\Omh(t)}(\bu\cdot\bn)q+\gN\int_{\partial\Omh(t)}\rho q,
\end{multline*}
i.e.\ exactly the $A$-part and the boundary part of $B_{mc}$.
Summing over $n$ gives \eqref{eq:mismatchid}.

For \eqref{eq:mismatch} we argue directly on the discrete
boundary (cf.\ \cite[Lemma~3.17]{BH}). On $\partial\Omh(t)$ we have
$\bn=\grad\phi^{\mathrm{lin}}/|\grad\phi^{\mathrm{lin}}|$
and $V_n^h=-\partial_t\phi^{\mathrm{lin}}/|\grad\phi^{\mathrm{lin}}|$, hence
\[
  \beta_n=\frac{\partial_t\phi^{\mathrm{lin}}+\bw\cdot\grad\phi^{\mathrm{lin}}}{|\grad\phi^{\mathrm{lin}}|}
  =\frac{\Dt\phi+\big(\partial_t(\phi^{\mathrm{lin}}-\phi)+\bw\cdot\grad(\phi^{\mathrm{lin}}-\phi)\big)}{|\grad\phi^{\mathrm{lin}}|}.
\]
Since $\partial\Om(t)$ moves with $\bw$, $\Dt\phi=0$ on $\partial\Om(t)$. For
$x\in\partial\Omh(t)$ let $\pi(x)\in\partial\Om(t)$ be its closest point; by
\eqref{eq:lsetacc} and the non-degeneracy, $|x-\pi(x)|\lesssim h^2+\Delta t^2$.
The bound $\|\Dt\phi\|_{W^{1,\infty}(U_\Gamma)}
\lesssim 1+\|\bw\|_{W^{1,\infty}}$ then gives
\begin{equation}
  |\Dt\phi(x,t)|\lesssim (h^2+\Delta t^2)(1+\|\bw\|_{W^{1,\infty}}).
\end{equation}
Further, the derivative bound in \eqref{eq:lsetacc} yields
\begin{equation}
  \big|\partial_t(\phi^{\mathrm{lin}}-\phi)
    +\bw\cdot\grad(\phi^{\mathrm{lin}}-\phi)\big|
    \lesssim (h+\Delta t)(1+\|\bw\|_\infty).
\end{equation}
The denominator satisfies $|\grad\phi^{\mathrm{lin}}|\ge c_\phi/2$ for $h,\Delta t$ small, again
by \eqref{eq:lsetacc} and the non-degeneracy. This proves \eqref{eq:mismatch}.
\end{proof}
For an exactly resolved geometry, $\beta_n=0$ and hence $B_h=B_{mc}$, cf.\ \cref{rem:exactgeom}.

\begin{lemma}[Special trace inequality]\label{lem:trace}
For $\bU\in\mathcal H^1_E$ and $\bV\in\Wh$, it holds
\begin{gather}
  \|\bU\|^2_{\dsQ}\lesssim h^{-1}\|\bU\|^2_{\EQ}+h\|\grad\bU\|^2_{\EQ},\label{eq:trace1}\\
  \|\bV\|^2_{\dsQ}\le C_{\mathrm{tr}}\,h^{-1}\big(\|\bV\|^2_{\Qh}+hJ(\bV,\bV)\big).\label{eq:trace2}
\end{gather}
Moreover, if $\bW$ is such that $\bW(\cdot,t)|_T\in P^{k_s}(T)^{d+1}$ for every $t$ and
every $T\times I_n\subseteq\EQn$, then $\|\bW\|^2_{\dsQ}\lesssim h^{-1}\|\bW\|^2_{\EQ}$.
\end{lemma}
\begin{proof}
By \cite[(3.24)]{BCHLM15}, for $T\times I_n\subseteq\EQn$, $t\in I_n$ and $v\in H^1(T)$,
$\|v\|^2_{\partial\Omh(t)\cap T}\le c(h^{-1}\|v\|^2_T+h\|\grad v\|^2_T)$ with
$c$ independent of the cut position.
Summing over $T$ and integrating over $t$ gives \eqref{eq:trace1}.
For $\bV\in\Wh$, \eqref{eq:trace2} follows from \eqref{eq:trace1}, \eqref{eq:gp3} and \eqref{eq:gp1}.
For polynomials $w\in P^{k_s}(T)$ the gradient term is bounded by the inverse inequality,
which gives the last statement.
\end{proof}

\subsection{Symmetric testing}
We show a first stability result.

\begin{lemma}\label{lem:symtest}
Let $\alpha>0$ and let $\Delta t$ be so small that $e^{\alpha\Delta t}\le2$. Then for all $\bU\in\Wh$
\begin{multline}\label{eq:symtest}
  B_h(\bU,\bU e^{-\alpha t}) {}+\tfrac12\tilde C\,h\,J(\bU,\bU)\\
  {}\ge \tfrac12\big(\alpha-|\dive\bw|_\infty-\tilde C\big)\|e^{-\alpha t/2}\bU\|^2_{\Qh}
  +\tfrac12\jnorm{e^{-\alpha t/2}\bU}^2+\gN\|e^{-\alpha t/2}\rho\|^2_{\dsQ},
\end{multline}
where $\jnorm{e^{-\alpha t/2}\bU}^2:=\sum_{n=1}^{N-1}e^{-\alpha t_n}\|\jump{\bU}^n\|^2_{\Omh(t_n)}+\|\bU_+^0\|^2_{\Omh(0)}+e^{-\alpha T}\|\bU_-^N\|^2_{\Omh(T)}$
and $\tilde C:=2(1+c_\Delta)C_{\mathrm{geo}}C_{\mathrm{tr}}(1+\|\bw\|_{W^{1,\infty}})$.
\end{lemma}
\begin{proof}
Let $\bV:=\bU e^{-\alpha t}$. We write $2B_h(\bU,\bV)=B_h(\bU,\bV)+B_{mc}(\bU,\bV)+(B_h-B_{mc})(\bU,\bV)$
and compute the first two terms from \eqref{eq:Bh}, \eqref{eq:Bmc}. For the material
derivative, $\Dt(\bU e^{-\alpha t})=e^{-\alpha t}\Dt\bU-\alpha e^{-\alpha t}\bU$, so
\[
  (\Dt\bU,\bV)_{\Qh}-(\bU,\Dt\bV)_{\Qh}-(\dive\bw\,\bU,\bV)_{\Qh}=\big((\alpha-\dive\bw)e^{-\alpha t}\bU,\bU\big)_{\Qh}.
\]
It holds that $(A\bU,\bV)_{\Qh}-(\bU,A\bV)_{\Qh}=(A\bU,e^{-\alpha t}\bU)_{\Qh}-(e^{-\alpha t}\bU,A\bU)_{\Qh}=0$,
since $e^{-\alpha t}$ is a scalar function of $t$. For the temporal jump terms, we have, using
$\bV_\pm^n=e^{-\alpha t_n}\bU_\pm^n$,
\begin{multline*}
  \sum_{n=1}^{N-1}\Big[(\jump{\bU}^n,\bV_+^n)-(\bU_-^n,\jump{\bV}^n)\Big]+(\bU_+^0,\bV_+^0)+(\bU_-^N,\bV_-^N)\\
  =\sum_{n=1}^{N-1}e^{-\alpha t_n}(\jump{\bU}^n,\bU_+^n-\bU_-^n)+\|\bU_+^0\|^2+e^{-\alpha T}\|\bU_-^N\|^2,
\end{multline*}
which is $\jnorm{e^{-\alpha t/2}\bU}^2$. The two boundary flux terms cancel, giving
\[
  N_h(\bU,\bV)+(\bu\cdot\bn,e^{-\alpha t}\rho)_{\dsQ}+\gN(\rho,e^{-\alpha t}\rho)_{\dsQ}
  =2\gN\|e^{-\alpha t/2}\rho\|^2_{\dsQ}.
\]
Altogether
\begin{multline*}
  2B_h(\bU,\bV)=\big((\alpha-\dive\bw)e^{-\alpha t}\bU,\bU\big)_{\Qh}+\jnorm{e^{-\alpha t/2}\bU}^2\\
  +2\gN\|e^{-\alpha t/2}\rho\|^2_{\dsQ}+(B_h-B_{mc})(\bU,\bV).
\end{multline*}
Since $\bU\cdot\bV=|e^{-\alpha t/2}\bU|^2$, the identity \eqref{eq:mismatchid} and the bound
\eqref{eq:mismatch} give
$|(B_h-B_{mc})(\bU,\bV)|\le C_{\mathrm{geo}}(h+\Delta t)(1+\|\bw\|_{W^{1,\infty}})\|e^{-\alpha t/2}\bU\|^2_{\dsQ}$.
Applying \eqref{eq:trace2} to $\bU$ on each time slab gives
\begin{align*}
  \tfrac{h}{C_{\mathrm{tr}}}\|e^{-\alpha t/2}\bU\|^2_{\dsQ}
  &\le \sum_n e^{-\alpha t_{n-1}}\big(h\,j_h^n(\bU,\bU)+\|\bU\|^2_{\Qhn}\big)\\
  &\le 2\big(\|e^{-\alpha t/2}\bU\|^2_{\Qh}+hJ(\bU,\bU)\big),
\end{align*}
where $e^{-\alpha t_{n-1}}\le e^{\alpha\Delta t}e^{-\alpha t}\le 2e^{-\alpha t}$ on $I_n$ was used.
With $h+\Delta t\le(1+c_\Delta)h$ this gives
$|(B_h-B_{mc})(\bU,\bV)|\le\tilde C\big(\|e^{-\alpha t/2}\bU\|^2_{\Qh}+hJ(\bU,\bU)\big)$, and the
claim follows.
\end{proof}

The test function $\bU e^{-\alpha t}$ used in \cref{lem:symtest} does not
belong to the fully discrete space $\Wh$. This motivates the following modified
test function, which will be used in the following stability analysis.
From now on, we choose $\alpha:=|\dive\bw|_\infty+\tilde C+2$.

\begin{lemma}\label{lem:symtest2}
Let $\alpha:=|\dive\bw|_\infty+\tilde C+2$. There are $h_0>0$, depending on $\alpha$, $T$,
$\gN$ and the constants of \cref{lem:Pkt,lem:gp,lem:LLh,lem:trace}, such that for all
$h\le h_0$ and all $\bU\in\Wh$
\begin{multline}\label{eq:symtest2}
  B_h(\bU,\Pkt(\bU e^{-\alpha t})) + J(\bU,\Pkt(\bU e^{-\alpha t}))\\
  \ge \tfrac14 e^{-\alpha T}\Big(\jnorm{\bU}^2+\|\bU\|^2_{\Qh}+\gN\|\rho\|^2_{\dsQ}+J(\bU,\bU)\Big)
  - h^{3/2}\|\Lh\bU\|^2_{\Qh}.
\end{multline}
\end{lemma}
\begin{proof}
We write $\Pkt(\bU e^{-\alpha t})=\bU e^{-\alpha t}-\bV_\Delta$ with
$\bV_\Delta:=(\mathrm{Id}-\Pkt)(\bU e^{-\alpha t})$. Applying \eqref{eq:commutator}
slabwise to $\bU\in\Wh$ with $\varphi=e^{-\alpha t}$, then \eqref{eq:gp3} in time and
$\Delta t\le1$, we obtain
\begingroup
\renewcommand{\mintagsep}{2pt}
\setlength{\belowdisplayskip}{3pt}
\setlength{\belowdisplayshortskip}{3pt}
\begin{gather}\label{eq:VDelta}
  \begin{aligned}
    \|\bV_\Delta\|^2_{\EQn}&\le C(\alpha)\Delta t^2\|\bU\|^2_{\EQn},\\
    \|\partial_t\bV_\Delta\|^2_{\EQn}&\le 2C(\alpha)\Delta t^2\big(\|\partial_t\bU\|^2_{\EQn}+\|\bU\|^2_{\EQn}\big)\lesssim C(\alpha)\|\bU\|^2_{\EQn}.
  \end{aligned}
\end{gather}
Since $\Pkt$ acts in time only, $\bV_\Delta(\cdot,t)|_T\in P^{k_s}(T)^{d+1}$ for every fixed
$t$, and the spatial inverse inequality and \cref{lem:trace} give
\setlength{\abovedisplayskip}{3pt}
\setlength{\jot}{0pt}
\begin{gather}
  \|\grad\bV_\Delta\|^2_{\EQn}\lesssim h^{-2}\|\bV_\Delta\|^2_{\EQn}\lesssim C(\alpha)\|\bU\|^2_{\EQn},\label{eq:VDelta2}\\
  \|\bV_\Delta\|^2_{\partial_s Q^{h,n}}\lesssim h^{-1}\|\bV_\Delta\|^2_{\EQn}\lesssim C(\alpha)h\|\bU\|^2_{\EQn}.\label{eq:VDelta3}
\end{gather}
\endgroup
 Finally, we use that, by \eqref{eq:gp1},
$\|\bU\|^2_{\EQ}\lesssim\|\bU\|^2_{\Qh}+hJ(\bU,\bU)$.

\noindent\emph{Step 1: the bilinear form.} We split
$B_h(\bU,\Pkt(\bU e^{-\alpha t}))=B_h(\bU,\bU e^{-\alpha t})-B_h(\bU,\bV_\Delta)$.
By \cref{lem:symtest}, we have, using $e^{-\alpha t}\ge e^{-\alpha T}$,
\[
  B_h(\bU,\bU e^{-\alpha t})\ge e^{-\alpha T}\Big(\|\bU\|^2_{\Qh}+\tfrac12\jnorm{\bU}^2+\gN\|\rho\|^2_{\dsQ}\Big)-\tfrac12\tilde C hJ(\bU,\bU).
\]
To estimate $B_h(\bU,\bV_\Delta)$, we bound the three groups of terms in \eqref{eq:Bh} separately.
\AddToHookNext{env/itemize/begin}{\setlength{\leftmargini}{1em}}
\begin{itemize}
\item \emph{The volume term.} Young's inequality with weight $h^{3/2}$, \eqref{eq:VDelta},
\cref{ass:ref}, and the triangle inequality with \cref{lem:LLh} give, using $h\le1$,
\begin{align*}
  &|(L\bU,\bV_\Delta)_{\Qh}|\le\tfrac{h^{3/2}}2\|L\bU\|^2_{\Qh}+\tfrac{h^{-3/2}}2\|\bV_\Delta\|^2_{\EQ}\\
  &\qquad\le h^{3/2}\|\Lh\bU\|^2_{\Qh}+h^{3/2}\|(L-\Lh)\bU\|^2_{\Qh}
  +\tfrac{c_\Delta^2}2C(\alpha)h^{1/2}\|\bU\|^2_{\EQ}\\
  &\qquad\le h^{3/2}\|\Lh\bU\|^2_{\Qh}
  +\big(C_L+C(\alpha)\big)\sqrt h\big(\|\bU\|^2_{\Qh}+J(\bU,\bU)\big).
\end{align*}
\item \emph{The temporal jump terms.} By Cauchy--Schwarz and Young's inequality with
weight $\sqrt h$, we obtain
\[
  \Big|\sum_{n=0}^{N-1}(\jump{\bU}^n,(\bV_\Delta)_+^n)_{\Omh(t_n)}\Big|
  \le\tfrac{\sqrt h}2\jnorm{\bU}^2+\tfrac{1}{2\sqrt h}\sum_{n=0}^{N-1}\|(\bV_\Delta)_+^n\|^2_{\Omh(t_n)}.
\]
The trace inequality in time on each prism $T\times I_{n+1}$, applied to
the smooth function $\bV_\Delta$, and \eqref{eq:VDelta} yield
\[
  \thickmuskip=2mu
  \|(\bV_\Delta)_+^n\|^2_{\Omh(t_n)}
  \lesssim\Delta t^{-1}\|\bV_\Delta\|^2_{E(Q^{h,n+1})}+\Delta t\|\partial_t\bV_\Delta\|^2_{E(Q^{h,n+1})}
  \lesssim C(\alpha)h\|\bU\|^2_{E(Q^{h,n+1})},
\]
so that the jump terms are bounded by $\tfrac{\sqrt h}2\jnorm{\bU}^2+C(\alpha)\sqrt h\|\bU\|^2_{\EQ}$.
\item \emph{The Nitsche term.} By \eqref{eq:VDelta3} and Young's inequality with weight
$e^{-\alpha T}$, we have
\begin{align*}
  |N_h(\bU,\bV_\Delta)|&\le(1+\gN)\|\rho\|_{\dsQ}\|\bV_\Delta\|_{\dsQ}\\
  &\le\tfrac12e^{-\alpha T}\gN\|\rho\|^2_{\dsQ}+\tfrac{e^{\alpha T}(1+\gN)^2}{2\gN}C(\alpha)h\|\bU\|^2_{\EQ}.
\end{align*}
\end{itemize}
Altogether we obtain, with \eqref{eq:gp1} for $\|\bU\|^2_{\EQ}$ and constants $C_a$, $C_b$
depending on $\alpha,\gN,c_\Delta,C_L$ but not on $T$,
\begin{multline*}
  B_h(\bU,\Pkt(\bU e^{-\alpha t}))\ge e^{-\alpha T}\Big(\|\bU\|^2_{\Qh}+\tfrac12\jnorm{\bU}^2+\tfrac12\gN\|\rho\|^2_{\dsQ}\Big)
  -h^{3/2}\|\Lh\bU\|^2_{\Qh}\\
  -\big(C_a\sqrt h+e^{\alpha T}C_bh\big)\Big(\|\bU\|^2_{\Qh}+\jnorm{\bU}^2+J(\bU,\bU)\Big)-\tfrac12\tilde ChJ(\bU,\bU),
\end{multline*}
where the term with $e^{\alpha T}$ stems from the Nitsche estimate and is kept separate
from the $\sqrt h$ terms on purpose, see below.

\noindent\emph{Step 2: the ghost penalty.} We use
$J(\bU,\Pkt(e^{-\alpha t}\bU))=J(\bU,e^{-\alpha t}\bU)-J(\bU,\bV_\Delta)$.
The weight $e^{-\alpha t}$ is a positive scalar inside the time integral of the patch
terms, hence $J(\bU,e^{-\alpha t}\bU)\ge e^{-\alpha T}J(\bU,\bU)$. By Cauchy--Schwarz,
Young, \eqref{eq:patch} and \eqref{eq:VDelta},
\begin{align*}
  |J(\bU,\bV_\Delta)|&\le\tfrac14e^{-\alpha T}J(\bU,\bU)+e^{\alpha T}\|\bV_\Delta\|^2_J
  \le\tfrac14e^{-\alpha T}J(\bU,\bU)+e^{\alpha T}C\,h^{-1}\|\bV_\Delta\|^2_{\EQ}\\
  &\le\tfrac14e^{-\alpha T}J(\bU,\bU)+e^{\alpha T}C(\alpha)\,h\,\|\bU\|^2_{\EQ}.
\end{align*}
Hence $J(\bU,\Pkt(e^{-\alpha t}\bU))\ge\tfrac34e^{-\alpha T}J(\bU,\bU)-e^{\alpha T}C(\alpha)h\big(\|\bU\|^2_{\Qh}+hJ(\bU,\bU)\big)$.

\noindent\emph{Step 3.} Adding both steps gives
\begin{multline*}
  B_h(\bU,\Pkt(\bU e^{-\alpha t}))+J(\bU,\Pkt(\bU e^{-\alpha t}))\\
  {}\ge e^{-\alpha T}\Big(\|\bU\|^2_{\Qh}+\tfrac12\jnorm{\bU}^2+\tfrac12\gN\|\rho\|^2_{\dsQ}+\tfrac34J(\bU,\bU)\Big)-h^{3/2}\|\Lh\bU\|^2_{\Qh}\\
  -\big(C_a\sqrt h+e^{\alpha T}(C_b+C(\alpha))h\big)\|\bU\|^2_{\Qh}-\big(C_a\sqrt h+e^{\alpha T}C_bh\big)\jnorm{\bU}^2\\
  -\big(C_a\sqrt h+\tfrac12\tilde Ch+e^{\alpha T}(C_b+C(\alpha))h\big)J(\bU,\bU).
\end{multline*}
Each of the three brackets is bounded by $C_a\sqrt h+e^{\alpha T}C_Bh$ with
$C_B:=C_b+C(\alpha)+\tfrac12\tilde C$. For $h\le c\,e^{-2\alpha T}$ with $c\le1$ this is at most
$\big(C_a\sqrt c+C_Bc\big)e^{-\alpha T}$, since $e^{\alpha T}h\le c\,e^{-\alpha T}$.
Hence, choosing $c$ such that $C_a\sqrt c\le\tfrac18$ and $C_Bc\le\tfrac18$
completes the proof.
\end{proof}

\subsection{Boundedness of the test functions}
Next, we show boundedness of the test functions that will be used in the
next subsection.

\begin{lemma}\label{lem:testbound}
For all $\bU\in\Wh$,
\begin{equation}
  \tnorm{h\Lh\bU}_j^2\lesssim(1+\gN)\tnorm{\bU}_j^2,\quad
  \tnorm{\Pkt(\bU e^{-\alpha t})}_j^2\lesssim\big(1+\alpha^2+C(\alpha)(1+\gN)\big)\tnorm{\bU}_j^2 .
\end{equation}
\end{lemma}
\begin{proof}
We start with some auxiliary bounds for $\Lh\bU=\partial_t\bU+\Osw\bW$,
where $\bW:=\bw_1\cdot\grad\bU+A\bU$.
By \eqref{eq:gp4}, \eqref{eq:patch}, \eqref{eq:osw} and \cref{lem:coef},
\begin{align}
  h^2 J(\Lh\bU,\Lh\bU)&\lesssim h^2 J(\partial_t\bU,\partial_t\bU)+h^2 J(\bW,\bW)
   +h^2\cdot h^{-1}\|(\mathrm{Id}-\Osw)\bW\|^2_{\EQ}\notag\\
  &\lesssim J(\bU,\bU)+(1+M_1^2)\,h^2J(\bW,\bW)\le C_J\big(J(\bU,\bU)+h\|\bU\|^2_{\Qh}\big).\label{eq:LhJ}
\end{align}
By the triangle inequality and \cref{lem:LLh},
\begin{multline}\label{eq:LhL2}
  h\|\Lh\bU\|^2_{\Qh}\le 2h\|L\bU\|^2_{\Qh}+2h\|(L-\Lh)\bU\|^2_{\Qh}\\
  \le 2h\|L\bU\|^2_{\Qh}+2C_L\big(\|\bU\|^2_{\Qh}+J(\bU,\bU)\big)\lesssim\tnorm{\bU}^2_j,
\end{multline}
and consequently, returning from $\EQ$ to $\Qh$ with \eqref{eq:gp1} applied to $\Lh\bU\in\Wh$,
\begin{equation}\label{eq:LhE}
  h\|\Lh\bU\|^2_{\EQ}\lesssim h^2J(\Lh\bU,\Lh\bU)+h\|\Lh\bU\|^2_{\Qh}\lesssim\tnorm{\bU}^2_j .
\end{equation}

\noindent\emph{First estimate.} We estimate the five summands of $\tnorm{h\Lh\bU}^2_j$.
\begingroup
\addtolength{\leftmargini}{-1.5em}
\begin{enumerate}
\item[(i)] \emph{Ghost penalty:} $J(h\Lh\bU,h\Lh\bU)\lesssim J(\bU,\bU)+h\|\bU\|^2_{\Qh}\le\tnorm{\bU}^2_j$ by \eqref{eq:LhJ}.
\item[(ii)] \emph{$L^2$ term:} $h^2\|\Lh\bU\|^2_{\Qh}\le h\|\Lh\bU\|^2_{\Qh}\lesssim\tnorm{\bU}^2_j$ by \eqref{eq:LhL2}.
\item[(iii)] \emph{Residual term:} Using $|L\bV|\lesssim|\partial_t\bV|+(1+\|\bw\|_\infty)|\grad\bV|$,
  \eqref{eq:gp3} applied piecewise on the full elements of $\EQn$, and \eqref{eq:LhE}, we obtain
  \begin{align*}
    h\|L(h\Lh\bU)\|^2_{\Qh}&\lesssim h^3\sum_{n=1}^N\big(\|\partial_t\Lh\bU\|^2_{\EQn}+\|\grad\Lh\bU\|^2_{\EQn}\big)\\
    &\lesssim h^3\big(\Delta t^{-2}+h^{-2}\big)\|\Lh\bU\|^2_{\EQ}
    \lesssim h\|\Lh\bU\|^2_{\EQ}\lesssim\tnorm{\bU}^2_j .
  \end{align*}
\item[(iv)] \emph{Temporal jump terms:} by \eqref{eq:gp2} and \eqref{eq:LhE}, we have
  \begin{align*}
    \jnorm{h\Lh\bU}^2&\le 2h^2\sum_{n=1}^N\Big(\|(\Lh\bU)_+^{n-1}\|^2_{\Omh(t_{n-1})}+\|(\Lh\bU)_-^{n}\|^2_{\Omh(t_{n})}\Big)\\
    &\lesssim h^2\Delta t^{-1}\sum_{n=1}^N\|\Lh\bU\|^2_{\EQn}
    \lesssim h\|\Lh\bU\|^2_{\EQ}\lesssim\tnorm{\bU}^2_j .
  \end{align*}
\item[(v)] \emph{Boundary term:} by \eqref{eq:trace2} applied to $\Lh\bU\in\Wh$, \eqref{eq:LhJ} and \eqref{eq:LhL2},
  \[
    \gN h^2\|(\Lh\bU)_\rho\|^2_{\dsQ}\le\gN C_{\mathrm{tr}}\big(h\|\Lh\bU\|^2_{\Qh}+h^2J(\Lh\bU,\Lh\bU)\big)\lesssim\gN\tnorm{\bU}^2_j .
  \]
\end{enumerate}

\noindent\emph{Second estimate.} Let $\bV:=\Pkt(\bU e^{-\alpha t})=\bU e^{-\alpha t}-\bV_\Delta$ as
in the proof of \cref{lem:symtest2}, where \eqref{eq:VDelta}--\eqref{eq:VDelta3} were
established, and $\|\bU\|^2_{\EQ}\lesssim\|\bU\|^2_{\Qh}+hJ(\bU,\bU)\le\tnorm{\bU}^2_j$.
We estimate again term by term.
\begin{enumerate}
\item[(i)] \emph{Ghost penalty:} by \eqref{eq:patch} and \eqref{eq:VDelta},
  $\|\bV\|^2_J\le 2J(\bU,\bU)+2\|\bV_\Delta\|^2_J\lesssim J(\bU,\bU)+h^{-1}\|\bV_\Delta\|^2_{\EQ}
  \lesssim J(\bU,\bU)+C(\alpha)h\|\bU\|^2_{\EQ}\lesssim\tnorm{\bU}^2_j$.
\item[(ii)] \emph{$L^2$ term:}
  $\|\bV\|^2_{\Qh}\le 2\|\bU\|^2_{\Qh}+2\|\bV_\Delta\|^2_{\EQ}\lesssim\|\bU\|^2_{\Qh}+C(\alpha)h^2\|\bU\|^2_{\EQ}\lesssim\tnorm{\bU}^2_j$.
\item[(iii)] \emph{Residual term:} since only $\partial_t$ acts on the weight,
  $L(\bU e^{-\alpha t})=e^{-\alpha t}L\bU-\alpha e^{-\alpha t}\bU$, hence
  $h\|L(\bU e^{-\alpha t})\|^2_{\Qh}\le 2h\|L\bU\|^2_{\Qh}+2\alpha^2h\|\bU\|^2_{\Qh}\le 2(1+\alpha^2)\tnorm{\bU}^2$,
  and by \eqref{eq:VDelta}, \eqref{eq:VDelta2}
  \begin{align*}
    h\|L\bV_\Delta\|^2_{\Qh}&\lesssim h\sum_{n=1}^N\big(\|\partial_t\bV_\Delta\|^2_{\EQn}+\|\grad\bV_\Delta\|^2_{\EQn}\big)\\
    &\lesssim C(\alpha)h\|\bU\|^2_{\EQ}\lesssim\tnorm{\bU}^2_j .
  \end{align*}
\item[(iv)] \emph{Temporal jump terms:} as $e^{-\alpha t}\le1$ is continuous,
  $\jnorm{\bU e^{-\alpha t}}\le\jnorm{\bU}$. For $\bV_\Delta$ the trace inequality in
  time on each $T\times I_n$ and \eqref{eq:VDelta} give
  \begin{align*}
    &\|\bV_\Delta(t_{n-1}^+)\|^2_{\Omh(t_{n-1})}+\|\bV_\Delta(t_n^-)\|^2_{\Omh(t_n)}\\
    &\qquad\lesssim\Delta t^{-1}\|\bV_\Delta\|^2_{\EQn}
      +\Delta t\|\partial_t\bV_\Delta\|^2_{\EQn}
      \lesssim C(\alpha)h\|\bU\|^2_{\EQn}.
  \end{align*}
  Hence, $\jnorm{\bV_\Delta}^2\lesssim C(\alpha)h\|\bU\|^2_{\EQ}\lesssim\tnorm{\bU}^2_j$.
\item[(v)] \emph{Boundary term:} by \eqref{eq:VDelta3},
  $\gN\|\bV_\rho\|^2_{\dsQ}\le 2\gN\|\rho\|^2_{\dsQ}+2\gN\|\bV_\Delta\|^2_{\dsQ}
  \lesssim\gN\|\rho\|^2_{\dsQ}+\gN C(\alpha)h\|\bU\|^2_{\EQ}\lesssim(1+\gN C(\alpha))\tnorm{\bU}^2_j$.
\end{enumerate}
\endgroup

\noindent Altogether, the statement of \cref{lem:testbound} follows.
\end{proof}

\subsection{Testing with the discrete residual}
A further ingredient of the stability analysis results from testing with
the discrete residual $h\Lh\bU$.

\begin{lemma}\label{lem:restest}
For all $\bU\in\Wh$, it holds with $C^B_{\ref{lem:restest}}\lesssim 1+\gN+\gN^{-1}$ that
\begin{multline}\label{eq:restest}
  B_h(\bU,h\Lh\bU)+J(\bU,h\Lh\bU)\ge \tfrac14\,h\|\Lh\bU\|^2_{\Qh}\\
  - C_{\ref{lem:restest}}^B\Big(\jnorm{\bU}^2+\|\bU\|^2_{\Qh}+\gN\|\rho\|^2_{\dsQ}+J(\bU,\bU)\Big).
\end{multline}
\end{lemma}
\begin{proof}
By \eqref{eq:Bh}, the left-hand side consists of the volume term
$h(L\bU,\Lh\bU)_{\Qh}$, the temporal jump terms, the Nitsche term and the
ghost penalty term. We bound the last three from below
by the negative terms in the second line and the first by a
positive multiple of $h\|\Lh\bU\|^2_{\Qh}$.

\noindent\emph{Ghost penalty.} By Cauchy--Schwarz, Young and \eqref{eq:LhJ},
\[
  hJ(\bU,\Lh\bU)\ge-\tfrac12J(\bU,\bU)-\tfrac12h^2J(\Lh\bU,\Lh\bU)\ge-\tfrac{1+C_J}2J(\bU,\bU)-\tfrac{C_J}2h\|\bU\|^2_{\Qh}.
\]

\noindent\emph{Volume term.} Splitting $L\bU$ into $\Lh\bU$ and $(L-\Lh)\bU$ and using
Young's inequality and \cref{lem:LLh} gives
\[
  h(L\bU,\Lh\bU)_{\Qh}\ge\tfrac h2\|\Lh\bU\|^2_{\Qh}-\tfrac{C_L}2\big(\|\bU\|^2_{\Qh}+J(\bU,\bU)\big).
\]
\noindent\emph{Temporal jump terms.} By Cauchy--Schwarz and Young with a parameter $\epsilon_1>0$,
\begin{multline*}
  \Big|h\sum_{n=1}^{N-1}(\jump{\bU}^n,(\Lh\bU)_+^n)_{\Omh(t_n)}+h(\bU_+^0,(\Lh\bU)_+^0)_{\Omh(0)}\Big|\\
  \le\frac{1}{2\epsilon_1}\jnorm{\bU}^2+\frac{\epsilon_1}{2}\sum_{n=0}^{N-1}h^2\|(\Lh\bU)_+^n\|^2_{\Omh(t_n)},
\end{multline*}
and by \eqref{eq:gp2}, \eqref{eq:gp1}, \eqref{eq:LhJ},
\begin{align*}
  \sum_{n=0}^{N-1}h^2\|(\Lh\bU)_+^n\|^2_{\Omh(t_n)}&\lesssim h^2\Delta t^{-1}\|\Lh\bU\|^2_{\EQ}
  \lesssim h^2J(\Lh\bU,\Lh\bU)+h\|\Lh\bU\|^2_{\Qh}\\
  &\le C_2\big(J(\bU,\bU)+h\|\bU\|^2_{\Qh}+h\|\Lh\bU\|^2_{\Qh}\big).
\end{align*}

\noindent\emph{Nitsche term.} Splitting $N_h$ into its flux part and its penalty part and using
Young with a parameter $\epsilon_2>0$, we obtain
\begin{align*}
  h|N_h(\bU,\Lh\bU)|&\le(1+\gN)\,h\|\rho\|_{\dsQ}\|\Lh\bU\|_{\dsQ}\\
  &\le\tfrac{\epsilon_2}{2}\,h^2\|\Lh\bU\|^2_{\dsQ}+\frac{(1+\gN)^2}{2\epsilon_2\gN}\,\gN\|\rho\|^2_{\dsQ},
\end{align*}
and combining \eqref{eq:trace2} and \eqref{eq:LhJ} gives
\[
  h^2\|\Lh\bU\|^2_{\dsQ}\le C_{\mathrm{tr}}\big(h\|\Lh\bU\|^2_{\Qh}+C_J(J(\bU,\bU)+h\|\bU\|^2_{\Qh})\big).
\]
\noindent\emph{Conclusion.} Choosing $\epsilon_1:=1/(4C_2)$ and $\epsilon_2:=1/(4C_{\mathrm{tr}})$,
independently of $\gN$, the two negative multiples of $h\|\Lh\bU\|^2_{\Qh}$ are
$\tfrac18h\|\Lh\bU\|^2_{\Qh}$ each, so that $\tfrac14h\|\Lh\bU\|^2_{\Qh}$ of the volume
term remains, and \eqref{eq:restest} follows with
$C^B\lesssim 1+C_J+C_L+C_2+(1+\gN)^2/\gN$.
\end{proof}

\begin{remark}[Choice of the test function]
The estimate of the volume term in the proof of \cref{lem:restest}
motivates testing with the full discrete residual $h\Lh\bU$ instead of
$h\Dth\bU$. The latter would result in the cross term $h(A\bU,\Dth\bU)_{\Qh}$.
For the first part, the spatial inverse inequality \eqref{eq:gp3} and the extension estimate \eqref{eq:gp1} give
\[
  h\|A\bU\|^2_{\Qh}\lesssim h^{-1}\big(\|\bU\|^2_{\Qh}+hJ(\bU,\bU)\big).
\]
This term cannot be absorbed into the positive $L^2$ contribution to the stability bound
(with an $h$-independent coefficient) due to the factor $h^{-1}$ in front of $\|\bU\|^2_{\Qh}$.
\end{remark}

\subsection{Inf-sup stability}
Now, we are able to prove our final stability result.

\begin{theorem}\label{thm:infsup}
Let $\alpha:=|\dive\bw|_\infty+\tilde C+2$ and $h\le h_0$ as in \cref{lem:symtest2}. For every
$\bU\in\Wh\setminus\{0\}$ there is $\tilde\bV(\bU)\in\Wh\setminus\{0\}$ with
\begin{equation}\label{eq:infsup}
  B_h(\bU,\tilde\bV(\bU))+J(\bU,\tilde\bV(\bU))\ge c\,e^{-\alpha T}\tnorm{\bU}_j\,\tnorm{\tilde\bV(\bU)}_j ,
\end{equation}
where $c>0$ depends on $\gN$, $\alpha$ and the constants of the preceding lemmas but
not on $h$, $\Delta t$ or the cut configuration. In particular, \eqref{eq:disc} has a
unique solution.
\end{theorem}
\begin{proof}
Set $\tilde\bV(\bU):=C\,\Pkt(\bU e^{-\alpha t})+e^{-\alpha T}h\Lh\bU$ with
$C:=4\,(\tfrac14+C^B_{\ref{lem:restest}})$. By linearity, \cref{lem:symtest2} and
\cref{lem:restest} result in
\begin{align*}
  &B_h(\bU,\tilde\bV(\bU))+J(\bU,\tilde\bV(\bU))\\
  &\quad\ge C\Big[\tfrac14e^{-\alpha T}\mathcal N(\bU)-h^{3/2}\|\Lh\bU\|^2_{\Qh}\Big]
  +e^{-\alpha T}\Big[\tfrac14h\|\Lh\bU\|^2_{\Qh}-C^B_{\ref{lem:restest}}\mathcal N(\bU)\Big]\\
  &\quad\ge\tfrac14e^{-\alpha T}\mathcal N(\bU)+\big(\tfrac14e^{-\alpha T}-Ch^{1/2}\big)h\|\Lh\bU\|^2_{\Qh},
\end{align*}
where $\mathcal N(\bU):=\jnorm{\bU}^2+\|\bU\|^2_{\Qh}+\gN\|\rho\|^2_{\dsQ}+J(\bU,\bU)$.
Decreasing $h_0$ such that $Ch^{1/2}\le\tfrac18e^{-\alpha T}$,
the last bracket is at least $\tfrac18e^{-\alpha T}$, and the right-hand side is in particular
positive for $\bU\neq0$, so that $\tilde\bV(\bU)\neq0$.
Finally, arguing as in \eqref{eq:LhL2},
\begin{equation}
  \medmuskip=.25mu
  \thickmuskip=2mu
  h\|L\bU\|^2_{\Qh}
  \le 2h\|\Lh\bU\|^2_{\Qh}+2C_L(\|\bU\|^2_{\Qh}+J(\bU,\bU))
  {}\le 2h\|\Lh\bU\|^2_{\Qh}+2C_L\mathcal N(\bU).
\end{equation}
Hence, there exists $c'>0$ such that
\begin{equation}
  B_h(\bU,\tilde\bV(\bU))+J(\bU,\tilde\bV(\bU))
    \ge c'e^{-\alpha T}\tnorm{\bU}^2_j.
\end{equation}
The estimate follows from \cref{lem:testbound}, which gives
$\tnorm{\tilde\bV(\bU)}_j\lesssim(C+1)(1+\alpha^2+C(\alpha)(1+\gN))^{1/2}\tnorm{\bU}_j$.
Uniqueness follows from \eqref{eq:infsup}, and existence from uniqueness in finite dimensions.
\end{proof}

\section{Error analysis}\label{sec:error}

To complete the error analysis, we establish continuity of the bilinear
form, as well as consistency and interpolation estimates.

\begin{lemma}[Continuity]\label{lem:cont}
For some $C_{\ref{lem:cont}}\lesssim1+|\dive\bw|_\infty+\gN^{-1/2}$, we have
\begin{equation}
  B_h(\bU,\bV)\le C_{\ref{lem:cont}}\tnorm{\bU}_*\tnorm{\bV}_j
  \qquad\text{for all }\bU\in\mathcal H^1_E\text{ and }\bV\in\Wh.
\end{equation}
\end{lemma}
\begin{proof}
By \cref{lem:mismatch}, $B_h(\bU,\bV)\le|B_{mc}(\bU,\bV)|+|B_h(\bU,\bV)-B_{mc}(\bU,\bV)|$.
We estimate the terms of $B_{mc}$ in \eqref{eq:Bmc} one by one with Cauchy--Schwarz:
\begingroup
\small
\begin{gather*}
\begin{aligned}
  |(\bU,L\bV)_{\Qh}|
  &\le h^{-1/2}\|\bU\|_{\Qh}\,h^{1/2}\|L\bV\|_{\Qh}\le\tnorm{\bU}_*\tnorm{\bV},\\
  |(\dive\bw\,\bU,\bV)_{\Qh}|&\le|\dive\bw|_\infty\|\bU\|_{\Qh}\|\bV\|_{\Qh},\\
  \Big|\sum_{n=1}^{N-1}(\bU_-^n,\jump{\bV}^n)_{\Omh(t_n)}\Big|
  +|(\bU_-^N,\bV_-^N)_{\Omh(t_N)}|
  &\le\Big(\sum_{n=1}^N\|\bU_-^n\|^2_{\Omh(t_n)}\Big)^{1/2}\jnorm{\bV},
\end{aligned}\\
  |(\bu\cdot\bn,q)_{\dsQ}|+\gN|(\rho,q)_{\dsQ}|
  \le\big(\gN^{-1/2}\|\bU\|_{\dsQ}+\gN^{1/2}\|\rho\|_{\dsQ}\big)\,\gN^{1/2}\|q\|_{\dsQ}.
\end{gather*}
\endgroup
 For the last term, we use $\gN^{1/2}\|\rho\|_{\dsQ}\le\tnorm{\bU}_*$,
$\gN^{1/2}\|q\|_{\dsQ}\le\tnorm{\bV}$, and the fact that for
$\bU\in\mathcal H^1_E$, \eqref{eq:trace1} gives
$\|\bU\|_{\dsQ}\lesssim h^{-1/2}\|\bU\|_{\EQ}+h^{1/2}\|\grad\bU\|_{\EQ}\le\tnorm{\bU}_*$.
For the mismatch, \cref{lem:mismatch}, \eqref{eq:trace1} for $\bU$ and \eqref{eq:trace2}
for $\bV\in\Wh$ yield
\begin{align*}
  |B_h(\bU,\bV)-B_{mc}(\bU,\bV)|&\lesssim h\,\|\bU\|_{\dsQ}\|\bV\|_{\dsQ}\\
  &\lesssim h\,\tnorm{\bU}_*\,h^{-1/2}\big(\|\bV\|_{\Qh}+h^{1/2}\|\bV\|_J\big)
  \lesssim h^{1/2}\tnorm{\bU}_*\tnorm{\bV}_j .
\end{align*}
\end{proof}

\begin{lemma}[Consistency]\label{lem:consist}
For the extended solution $\bU^e$ and all $\bV\in\Wh$,
\begin{equation}\label{eq:consist}
  B_h(\bU^e,\bV)=f_h(\bV)+E_D(\bV),
\end{equation}
where the datum mismatch functional
$E_D(\bV):=-(\rho^e-\rho_D^h,\bv\cdot\bn)_{\dsQ}+\gN(\rho^e-\rho_D^h,q)_{\dsQ}$
satisfies
\begin{equation}\label{eq:ED}
  |E_D(\bV)|\le C_E\,\big(h^{-1/2}+\gN^{1/2}\big)\,\|\rho^e-\rho_D^h\|_{\dsQ}\,\tnorm{\bV}_j .
\end{equation}
In particular $E_D=0$ if $\rho_D^h=\rho^e|_{\dsQ}$.
\end{lemma}
\begin{proof}
$\bU^e$ satisfies $L\bU^e=\bF^e$ pointwise on $\Qh\subset U$, is continuous across the
slab boundaries, so that all jump terms vanish, and fulfills $\bU^e(\cdot,0)=\bU_0^e$.
Multiplying $L\bU^e=\bF^e$ by $\bV$ and integrating over $\Qhn$ gives
\begin{equation}
  B_h(\bU^e,\bV)-N_h(\bU^e,\bV)
    =f_h(\bV)+(\rho_D^h,\bv\cdot\bn)_{\dsQ}-\gN(\rho_D^h,q)_{\dsQ},
\end{equation}
and the difference of the two Nitsche terms is $E_D(\bV)$. To show \eqref{eq:ED}, we use
Cauchy--Schwarz, \eqref{eq:trace2} for the discrete function $\bv$, i.e.\
$\|\bv\cdot\bn\|_{\dsQ}\le C_{\mathrm{tr}}^{1/2}h^{-1/2}(\|\bV\|_{\Qh}+h^{1/2}\|\bV\|_J)$, and
$\gN^{1/2}\|q\|_{\dsQ}\le\tnorm{\bV}$ for the penalty part.
\end{proof}

\begin{remark}[Physical boundary datum and boundary value correction]\label[remark]{rem:physbc}
For $x\in\partial\Omh(t)$ with closest point $\pi(x)\in\partial\Om(t)$ and
$d(x):=\pi(x)-x$, we have $|d|=O(h^2)$ by \eqref{eq:lsetacc} and the non-degeneracy of $\phi$.
Taylor expansion gives
\begin{equation}\label{eq:datum}
  \rho^e(x)=\rho_D(\pi(x))-d(x)\cdot\grad\rho^e(x)+R(x),\qquad
  |R(x)|\lesssim|d|^2\,\|\rho^e\|_{W^{2,\infty}(U)}
\end{equation}
for $\rho^e\in W^{2,\infty}(U)$.
The projected physical datum $\rho_D^h=\rho_D(\pi(x))$ satisfies \cref{ass:datum} with $m=2$: writing
$\rho^e(x)-\rho^e(\pi(x))$ as the integral of $\grad\rho^e$ along the normal segment from
$x$ to $\pi(x)$, of length $\varepsilon\lesssim h^2$, Cauchy--Schwarz gives
$\|\rho^e-\rho_D\circ\pi\|^2_{\partial\Omh(t)}\lesssim\varepsilon\|\grad\rho^e\|^2_{U_\varepsilon(t)}$
on the strip $U_\varepsilon(t)$ of width $\varepsilon$ around $\partial\Om(t)$, and integrating
the trace inequality over the parallel surfaces of the strip gives
$\|\grad\rho^e\|^2_{U_\varepsilon(t)}\lesssim\varepsilon\|\rho^e\|^2_{H^2(U_\delta(t))}$.
Hence, after integration in time,
\begin{equation}\label{eq:datumP}
  \|\rho^e-\rho_D\circ\pi\|_{\dsQ}\lesssim h^2\,\|\rho^e\|_{L^2(0,T;H^2(U_\delta(t)))}.
\end{equation}
\Cref{thm:apriori} then gives the rate $h^{3/2}$, which is the optimal one for $k_s=k_t=1$.

The boundary value correction $\rho_D^h=\rho_D(\pi(x))-d\cdot\grad\rho_h$ of option (ii) in
\cref{sec:datum} satisfies
$\rho^e-\rho_D^h=d\cdot\grad(\rho_h-\rho^e)+R$ with the Taylor remainder $R$ of
\eqref{eq:datum}, for which the same normal-segment argument gives
$\|R\|_{\dsQ}\lesssim h^4\|\rho^e\|_{L^2(0,T;H^3(U_\delta(t)))}$.
Note that this approach requires a modification of the bilinear form by
$-(d\cdot\grad\rho,\bv\cdot\bn)_{\dsQ}+\gN(d\cdot\grad\rho,q)_{\dsQ}$,
which is not covered by the error analysis in this paper. However, its
numerical behaviour will be reported in Subsection~\ref{sec:num:disc}.
\end{remark}

\noindent The error analysis will be based on the following Strang-type estimate.

\begin{proposition}[Strang-type estimate]\label[proposition]{prop:strang}
Let the assumptions of \cref{thm:infsup} hold. Then
it holds for the extended solution $\bU^e$ defined in Subsection~\ref{sec:datum}
and the discrete solution $\bU_h$ defined by \eqref{eq:disc} that
\begin{equation}\label{eq:strang}
  \tnorm{\bU^e-\bU_h}\lesssim e^{\alpha T}\Big(\inf_{\bW_h\in\Wh}\big(\tnorm{\bU^e-\bW_h}_*+\|\bW_h\|_J\big)
  +\big(h^{-1/2}+\gN^{1/2}\big)\|\rho^e-\rho_D^h\|_{\dsQ}\Big).
\end{equation}
\end{proposition}
\begin{proof}
Let $\bW_h\in\Wh$ and $\bE_h:=\bW_h-\bU_h\in\Wh$. By \cref{thm:infsup} there is
$\tilde\bV=\tilde\bV(\bE_h)$ with
$c\,e^{-\alpha T}\tnorm{\bE_h}_j\tnorm{\tilde\bV}_j\le B_h(\bE_h,\tilde\bV)+J(\bE_h,\tilde\bV)$.
By \cref{lem:consist} and \eqref{eq:disc},
$B_h(\bU_h,\tilde\bV)+J(\bU_h,\tilde\bV)=f_h(\tilde\bV)=B_h(\bU^e,\tilde\bV)-E_D(\tilde\bV)$.
Hence, we have by \cref{lem:cont}, Cauchy--Schwarz for $J$ and \eqref{eq:ED}
\begin{multline*}
  B_h(\bE_h,\tilde\bV)+J(\bE_h,\tilde\bV)=B_h(\bW_h-\bU^e,\tilde\bV)+J(\bW_h,\tilde\bV)+E_D(\tilde\bV)\\
  {}\le\Big(C_{\ref{lem:cont}}\tnorm{\bW_h-\bU^e}_*+\|\bW_h\|_J
  +C_E(h^{-1/2}+\gN^{1/2})\|\rho^e-\rho_D^h\|_{\dsQ}\Big)\tnorm{\tilde\bV}_j.
\end{multline*}
Dividing by $\tnorm{\tilde\bV}_j$ and
using $\tnorm{\bU^e-\bU_h}\le\tnorm{\bU^e-\bW_h}+\tnorm{\bE_h}_j$ proves \eqref{eq:strang}.
\end{proof}

\begin{lemma}[Interpolation]\label{lem:interp}
We write $|\bU|_s:=\|\bU\|_{H^s(\EQ)}$ and $|\bU|_{s,n}:=\|\bU\|_{H^s(\EQn)}$.
Let $\mathcal E_n:=\bigcup\{T\mid T\times I_n\subseteq\EQn\}$, which contains $\Omh(t)$ for $t\in I_n$.
There exists an interpolation operator $\Pi^k\colon H^{\max(k_s,k_t)+2}(\EQ)^{d+1}\to\Wh$
such that for all smooth enough $\bU$ and $(l_t,l_s)\in\{(0,0),(1,0),(0,1)\}$, it holds that
\begin{gather}
  \|\partial_t^{l_t}\grad^{l_s}(\bU-\Pi^k\bU)\|_{\EQ}\lesssim\Delta t^{k_t+1-l_t}|\bU|_{k_t+1+l_s}+h^{k_s+1-l_s}|\bU|_{k_s+1+l_t},\label{eq:int1}\\
  \|(\bU-\Pi^k\bU)(t)\|_{\mathcal E_n}\lesssim\Delta t^{k_t+\frac12}|\bU|_{k_t+1,n}+\Delta t^{-\frac12}h^{k_s+1}|\bU|_{k_s+1,n}\quad(t\in I_n),\label{eq:int4}\\
  \|\Pi^k\bU\|_J\lesssim\sqrt{\gamma_J}\,h^{k_s+\frac12}|\bU|_{k_s+1}.\label{eq:int5}
\end{gather}
\end{lemma}
\begin{proof}
\eqref{eq:int1} and \eqref{eq:int4} have been proven in \cite[Thm.~4.3]{BH}.
For \eqref{eq:int5} we use the argument of \cite[Prop.~3.26]{Preuss18} with the scaling $j=-1$.
On a facet patch,
\begin{equation}
  \thickmuskip=3.5mu
  \jump{\Pi^k\bU}_{\omega_F}|_{T_1}
    =\Pi^k\bU-E^p(\Pi^k\bU|_{T_2})
    =(\Pi^k\bU-\bU)|_{T_1}-\big(E^p(\Pi^k\bU|_{T_2})-\bU|_{T_1}\big).
\end{equation}
With the weight $\gamma_Jh^{-1}$ in $\|\cdot\|_J$,
this gives $\|\Pi^k\bU\|^2_J\lesssim\gamma_Jh^{2k_s+1}\|\bU\|^2_{H^{k_s+1}(\EQ)}$.
\end{proof}

\begin{theorem}[A priori error bound]\label{thm:apriori}
Let \cref{ass:geom,ass:datum,ass:ref} hold and assume $h\le h_0$ as in \cref{thm:infsup}.
Let $\bU\in H^{r}(Q)$, $r=\max(k_s,k_t)+2$, solve \eqref{eq:bc}--\eqref{eq:sys}
with the prescribed initial data, and let $\bU_h$ solve \eqref{eq:disc}. Then
\begin{equation}\label{eq:apriori}
  \tnorm{\bU^e-\bU_h}\lesssim e^{\alpha T}\Big(h^{\min(k_s,k_t)+\frac12}\|\bU\|_{H^{r}(Q)}+C_D\,h^{m-\frac12}\Big).
\end{equation}
\end{theorem}
\begin{proof}
We choose $\bW_h:=\Pi^k\bU^e$ in \eqref{eq:strang} and write $\eta:=\bU^e-\Pi^k\bU^e$
and $k_{\min}:=\min(k_s,k_t)$. By \cref{ass:ref} all powers of $\Delta t$ may be replaced by
powers of $h$. It remains to bound the terms of $\tnorm{\eta}_*^2$, \eqref{eq:starnorm}.
\begin{itemize}
\item \emph{Residual:} $|L\eta|\lesssim|\partial_t\eta|+(1+\|\bw\|_\infty)|\grad\eta|$, so by
  \eqref{eq:int1} with $l_t+l_s=1$
  \[
    h\|L\eta\|^2_{\Qh}\lesssim h\big(h^{2k_t}+h^{2k_s}\big)|\bU^e|^2_{r}\lesssim h^{2k_{\min}+1}|\bU^e|^2_{r}.
  \]
\item \emph{$L^2$ terms:} By \eqref{eq:int1} with $l_t=0$, using $h\le1$, we have
  \begin{equation}
    \|\eta\|^2_{\Qh}+h^{-1}\|\eta\|^2_{\EQ}+h\|\grad\eta\|^2_{\EQ}
      \lesssim h^{2k_{\min}+1}|\bU^e|^2_{r}.
  \end{equation}
\item \emph{Jumps and traces:} We have
  \[
    \jnorm{\eta}^2+\sum_{n=1}^N\|\eta_-^n\|^2_{\Omh(t_n)}\le3\sum_{n=1}^N\Big(\|\eta(t_{n-1}^+)\|^2_{\mathcal E_{n}}+\|\eta(t_n^-)\|^2_{\mathcal E_{n}}\Big).
  \]
  Applying \eqref{eq:int4} and summing over $n$ gives
  \begin{equation}
    \jnorm{\eta}^2+\sum_{n=1}^N\|\eta_-^n\|^2_{\Omh(t_n)}
      \lesssim(h^{2k_t+1}+h^{2k_s+1})|\bU^e|^2_{r}.
  \end{equation}
\item \emph{Boundary term:} By \eqref{eq:trace1} and \eqref{eq:int1} with $l_t=0$, we have
  \begin{equation}
    \gN\|\eta_\rho\|^2_{\dsQ}
      \lesssim\gN\big(h^{-1}\|\eta\|^2_{\EQ}+h\|\grad\eta\|^2_{\EQ}\big)
      \lesssim\gN h^{2k_{\min}+1}|\bU^e|^2_{r}.
  \end{equation}
\item \emph{Ghost penalty:} $\|\Pi^k\bU^e\|_J\lesssim\sqrt{\gamma_J}h^{k_s+1/2}|\bU^e|_{k_s+1}$ by \eqref{eq:int5}.
\end{itemize}
\smallskip
Inserting into \eqref{eq:strang}, using the boundedness of the extension,
$|\bU^e|_{r}\le\|\bU^e\|_{H^r(U)}\lesssim\|\bU\|_{H^r(Q)}$, and \cref{ass:datum} for the
datum term, gives \eqref{eq:apriori}.
\end{proof}

\Cref{thm:apriori} shows that the datum error is of the order of the
interpolation error if $m\ge\min(k_s,k_t)+1$. It vanishes for $\rho_D^h=\rho^e|_{\dsQ}$.
In particular, \Cref{thm:apriori} implies the following estimates.
\begin{corollary}\label[corollary]{cor:apriori}
Under the assumptions of \cref{thm:apriori},
\begin{gather}
  \|\bU^e-\bU_h\|_{\Qh}+\gN^{1/2}\|\rho^e-\rho_h\|_{\dsQ}\lesssim e^{\alpha T}\Big(h^{k_{\min}+\frac12}\|\bU\|_{H^{r}(Q)}+C_Dh^{m-\frac12}\Big),\\
  \|L(\bU^e-\bU_h)\|_{\Qh}\lesssim e^{\alpha T}\Big(h^{k_{\min}}\|\bU\|_{H^{r}(Q)}+C_Dh^{m-1}\Big),
  \quad k_{\min}:=\min(k_s,k_t).
\end{gather}
\end{corollary}
\begin{remark}[Exact geometry]\label[remark]{rem:exactgeom}
If the geometry is resolved exactly, $\Omh(t)=\Om(t)$, then $\beta_n=0$ in
\cref{lem:mismatch}, so that $B_h=B_{mc}$, and the physical datum $\rho_D$ can be used,
so that $E_D=0$. The remaining analysis is unchanged, and \eqref{eq:apriori} holds with
$C_D=0$ for all $k_s,k_t\ge1$.
\end{remark}

\section{Numerical experiments}\label{sec:num}
The method is implemented in \texttt{ngsxfem} \cite{ngsxfem} on top of \texttt{NGSolve}.
All experiments use the direct ghost penalty with $\gamma_J=0.05$, the Nitsche parameter
$\gN=1$, equal orders $k_s=k_t=k$, a sparse direct solver for the slab systems, and
structured simplicial background meshes with $2^{\ell+1}$ elements per coordinate
direction and $2^\ell$ time slabs on refinement level $\ell$, so that $\Delta t\simeq h$.
The scripts reproducing all runs are available at \url{https://github.com/fabianheimann/st_wave_release}.
All examples are posed on moving domains.

Two discrete geometries are compared. The \emph{P1 geometry} is the setting of the
analysis: $\Omh(t)=\{\phi^{\mathrm{lin}}(\cdot,t)<0\}$ with $\phi^{\mathrm{lin}}$ the
spatially piecewise linear nodal interpolation of $\phi$ at the $k_t+1$ temporal nodes
of each slab, without any mesh deformation, so that $\partial\Omh(t)$ is a polygon at
distance $O(h^2)$ from $\partial\Om(t)$. The \emph{isoparametric geometry} is the
space-time isoparametric mesh deformation of \cite{HLP23}, which maps the P1 geometry
onto an $O(h^{k+1})$ accurate approximation. We report the errors
\[
  \|\rho^e(T)-\rho_h(T^-)\|_{\Omh(T)},\qquad
  \|\bU^e-\bU_h\|_{\Qh},\qquad
  \|\rho^e-\rho_h\|_{\dsQ},
\]
where the last error is the most sensitive to the boundary datum.
Estimated orders of convergence (eoc) refer to consecutive levels.

We start with a simple two-dimensional example in \Cref{sec:num:disc}, present a
three-dimensional configuration in \Cref{sec:num:3d}, and conclude with the more
complex geometry of a moving submarine in \Cref{sec:num:sub}.

\subsection{Translating disc}\label{sec:num:disc}
We consider a disc of radius $R=0.5$ with centre $c(t)=(0,\tfrac1\pi\sin(2\pi t))$
up to $T=0.75$, embedded in the background domain $[-0.6,0.6]\times[-1,1]$.
The disc translates rigidly with velocity $\bw=(0,2\cos(2\pi t))$, such that $\dive\bw=0$. With $r$ the
distance to the moving centre, the exact solution is
\begin{equation}\label{eq:exsol}
  \rho=\varphi(r)\cos(\pi t),\qquad \bu=-\pi^{-1}\grad\varphi\,\sin(\pi t),\qquad
  \varphi(r)=\cos\big(\tfrac{\pi r}{2R}\big),
\end{equation}
which is transported with the domain ($\Dt\varphi=0$), so that $\mathbf f=0$ and
$g=-(\pi^2\varphi+\Delta\varphi)\sin(\pi t)/\pi$. Since $\varphi(R)=0$, the
solution satisfies $\rho=\rho_D=0$ on $\partial\Om(t)$, and
the formula \eqref{eq:exsol} defines a smooth extension $\bU^e$ to the whole background
domain. On the surrogate boundary $\partial\Omh(t)$ we compare three options, cf.\
\Cref{sec:datum}:
\begin{itemize}
\item[(E)] $\rho_D^h=\rho^e|_{\partial\Omh(t)}$ (the trace of the extended solution),
  which yields $C_D=0$ in the boundary error estimate \eqref{eq:assdatum}, but requires
  knowledge of the solution outside the physical domain;
\item[(P)] $\rho_D^h=\rho_D(\pi(x))=0$, the physical datum, cf.\ \cref{rem:physbc};
\item[(B)] the boundary value correction $\rho_D^h=\rho_D(\pi(x))-(\pi(x)-x)\cdot\grad\rho_h(x)$
  of \cite{BHL18,SMSR18}, option (ii) of \Cref{sec:datum}.
  For the signed distance function $\phi=r-R$, the closest-point displacement is computed as
  $\pi(x)-x=-\phi(x)\grad\phi(x)/|\grad\phi(x)|^2$.
\end{itemize}
For the isoparametric geometry, $\operatorname{dist}_{\mathrm H}(\partial\Omh(t),\partial\Om(t))\in O(h^{k+1})$,
so we use (P).

\smallskip
\paragraph[P1 geometry, $k=1$]{P1 geometry, $k=1$}
\Cref{tab:k1p1} shows the errors for $k=1$ on the P1 geometry with the data (E) and
(P). Both converge with second order in all three quantities, half an order
better than \cref{thm:apriori}, as is common for the transport case (see, e.g., \cite[Sec.~5]{BH})
and for CG discretisations of hyperbolic problems on structured meshes. With the exact
datum the error at the final time shows some superconvergence on the finer
levels. With the physical datum the errors are larger by a factor of up to $3$, but the
order is two in all quantities.

\begin{table}[htbp]
\centering\small
\caption{Translating disc, P1 geometry, $k_s=k_t=1$, datum (E) $\rho_D^h=\rho^e$ and
datum (P) $\rho_D^h=0$.}\label{tab:k1p1}
\begin{tabular}{l c r r r r r r}
\toprule
datum & $\ell$ & $\|\rho^e-\rho_h\|_{\Omh(T)}$ & eoc & $\|\bU^e-\bU_h\|_{\Qh}$ & eoc & $\|\rho^e-\rho_h\|_{\dsQ}$ & eoc \\
\midrule
$\rho_D^h=\rho^e$ & 2 & 7.04e-2 &  & 6.47e-2 &  & 4.80e-2 &  \\
 & 3 & 1.78e-2 & 1.98 & 1.91e-2 & 1.76 & 1.47e-2 & 1.71 \\
 & 4 & 2.91e-3 & 2.62 & 4.34e-3 & 2.13 & 3.53e-3 & 2.06 \\
 & 5 & 4.25e-4 & 2.78 & 9.90e-4 & 2.13 & 8.86e-4 & 1.99 \\
 & 6 & 7.31e-5 & 2.54 & 2.40e-4 & 2.05 & 2.22e-4 & 2.00 \\
\midrule
$\rho_D^h=0$ & 2 & 7.64e-2 &  & 7.70e-2 &  & 8.45e-2 &  \\
 & 3 & 1.91e-2 & 2.00 & 2.27e-2 & 1.76 & 2.28e-2 & 1.89 \\
 & 4 & 4.02e-3 & 2.25 & 5.69e-3 & 1.99 & 5.61e-3 & 2.02 \\
 & 5 & 9.03e-4 & 2.15 & 1.41e-3 & 2.01 & 1.40e-3 & 2.00 \\
 & 6 & 2.24e-4 & 2.01 & 3.54e-4 & 1.99 & 3.52e-4 & 2.00 \\
\bottomrule
\end{tabular}

\end{table}

\Cref{tab:p1ho} reports the errors for $k=2$ and $k=3$ on the P1 geometry.
With the exact extended datum
(E) the method converges with order $k+1$ in both cases, i.e.\ the $O(h^2)$ error of the
P1 geometry itself does not limit the order. This is in agreement with \cref{thm:apriori} for
$C_D=0$.
The physical datum (P) reduces the order to two in all three error quantities for both $k=2$
and $k=3$, as the datum error $d\,\partial_n\rho=O(h^2)$
of \eqref{eq:datum} dominates. This is the situation of \cref{rem:physbc}, and it shows
that the datum, not the geometry, limits the convergence order on the P1 geometry.
With the boundary value correction (B), the errors coincide with those of
the exact datum (E) to two digits for $k=2$ and $k=3$, and the orders $k+1$ are
recovered. The first-order Taylor term suffices also for $k=3$, where the remaining datum
error $O(d^2)=O(h^4)$ is below the discretisation error.

\begin{table}[htbp]
\centering\footnotesize
\caption{Translating disc, P1 geometry, $k_s=k_t=k\in\{2,3\}$.
The errors are $e_\rho=\rho^e-\rho_h$ and $e_U=\bU^e-\bU_h$.
The data are the exact extended datum (E), the physical datum (P) and the boundary
value correction (B).%
}\label{tab:p1ho}
\setlength{\tabcolsep}{1.5pt}
\begin{tabular}{@{}lc*{6}{rr}@{}}
\toprule
 & & \multicolumn{6}{c}{$k=2$} & \multicolumn{6}{c}{$k=3$} \\
\cmidrule(lr){3-8} \cmidrule(lr){9-14}
Datum & $\ell$ & $\|e_\rho\|_{\Omh(T)}$ & eoc & $\|e_U\|_{\Qh}$ & eoc & $\|e_\rho\|_{\dsQ}$ & eoc & $\|e_\rho\|_{\Omh(T)}$ & eoc & $\|e_U\|_{\Qh}$ & eoc & $\|e_\rho\|_{\dsQ}$ & eoc \\
\midrule
(E) & 2 & 8.33e-3 &  & 1.11e-2 &  & 9.73e-3 &  & 1.27e-3 &  & 1.75e-3 &  & 1.58e-3 &  \\
& 3 & 7.07e-4 & 3.56 & 1.41e-3 & 2.97 & 1.32e-3 & 2.88 & 4.28e-5 & 4.89 & 1.15e-4 & 3.93 & 1.14e-4 & 3.79 \\
& 4 & 4.46e-5 & 3.99 & 1.73e-4 & 3.03 & 1.74e-4 & 2.92 & 1.66e-6 & 4.69 & 7.12e-6 & 4.01 & 7.57e-6 & 3.91 \\
& 5 & 3.86e-6 & 3.53 & 2.15e-5 & 3.01 & 2.23e-5 & 2.96 & 9.41e-8 & 4.14 & 4.49e-7 & 3.99 & 4.76e-7 & 3.99 \\
\midrule
(P) & 2 & 1.11e-2 &  & 2.29e-2 &  & 2.72e-2 &  & 1.07e-2 &  & 2.22e-2 &  & 2.52e-2 &  \\
& 3 & 2.91e-3 & 1.93 & 5.61e-3 & 2.03 & 6.48e-3 & 2.07 & 3.06e-3 & 1.80 & 5.54e-3 & 2.00 & 6.29e-3 & 2.00 \\
& 4 & 7.61e-4 & 1.94 & 1.37e-3 & 2.03 & 1.56e-3 & 2.06 & 7.84e-4 & 1.96 & 1.38e-3 & 2.00 & 1.58e-3 & 1.99 \\
& 5 & 1.98e-4 & 1.94 & 3.46e-4 & 1.99 & 3.86e-4 & 2.01 & 2.01e-4 & 1.96 & 3.49e-4 & 1.99 & 3.98e-4 & 1.99 \\
\midrule
(B) & 2 & 8.16e-3 &  & 1.12e-2 &  & 9.44e-3 &  & 1.29e-3 &  & 1.75e-3 &  & 1.65e-3 &  \\
& 3 & 7.13e-4 & 3.52 & 1.42e-3 & 2.99 & 1.29e-3 & 2.87 & 4.32e-5 & 4.90 & 1.15e-4 & 3.93 & 1.14e-4 & 3.86 \\
& 4 & 4.47e-5 & 3.99 & 1.73e-4 & 3.03 & 1.72e-4 & 2.91 & 1.65e-6 & 4.71 & 7.12e-6 & 4.01 & 7.56e-6 & 3.91 \\
& 5 & 3.87e-6 & 3.53 & 2.15e-5 & 3.01 & 2.22e-5 & 2.95 & 9.41e-8 & 4.13 & 4.49e-7 & 3.99 & 4.76e-7 & 3.99 \\
\bottomrule
\end{tabular}

\end{table}

\paragraph{Isoparametric geometry}
\Cref{tab:iso} shows results using an isoparametric geometry with the physical datum (P). Here
$\partial\Omh(t)$ is $O(h^{k+1})$ close to $\partial\Om(t)$, so the physical datum
commits an error of the order of the discretisation error and no correction is needed.
For $k=1,2,3$ the orders $k+1$ are obtained in all three quantities, and for
$k=2,3$ the errors differ by at most $20\%$ from those of the P1 geometry with the
corrected datum (B).

\begin{table}[htbp]
\centering\small
\caption{Translating disc, isoparametric geometry, physical datum $\rho_D^h=0$,
$k_s=k_t=k\in\{1,2,3\}$.}\label{tab:iso}
\begin{tabular}{l c r r r r r r}
\toprule
 & $\ell$ & $\|\rho^e-\rho_h\|_{\Omh(T)}$ & eoc & $\|\bU^e-\bU_h\|_{\Qh}$ & eoc & $\|\rho^e-\rho_h\|_{\dsQ}$ & eoc \\
\midrule
$k=1$ & 2 & 7.69e-2 &  & 7.48e-2 &  & 7.72e-2 &  \\
 & 3 & 1.95e-2 & 1.98 & 2.16e-2 & 1.80 & 2.09e-2 & 1.89 \\
 & 4 & 4.09e-3 & 2.25 & 5.30e-3 & 2.03 & 5.11e-3 & 2.03 \\
 & 5 & 8.95e-4 & 2.19 & 1.30e-3 & 2.03 & 1.28e-3 & 2.00 \\
 & 6 & 2.17e-4 & 2.04 & 3.24e-4 & 2.00 & 3.20e-4 & 2.00 \\
\midrule
$k=2$ & 2 & 8.68e-3 &  & 1.13e-2 &  & 1.03e-2 &  \\
 & 3 & 7.49e-4 & 3.54 & 1.43e-3 & 2.98 & 1.44e-3 & 2.85 \\
 & 4 & 4.83e-5 & 3.95 & 1.74e-4 & 3.04 & 1.92e-4 & 2.90 \\
 & 5 & 4.04e-6 & 3.58 & 2.15e-5 & 3.02 & 2.48e-5 & 2.95 \\
\midrule
$k=3$ & 2 & 2.71e-3 &  & 4.20e-3 &  & 2.69e-3 &  \\
 & 3 & 4.71e-5 & 5.84 & 1.21e-4 & 5.12 & 1.33e-4 & 4.34 \\
 & 4 & 1.84e-6 & 4.68 & 7.38e-6 & 4.03 & 8.70e-6 & 3.93 \\
 & 5 & 1.04e-7 & 4.15 & 4.60e-7 & 4.00 & 5.46e-7 & 3.99 \\
\bottomrule
\end{tabular}

\end{table}

\subsection{A three-dimensional example}\label{sec:num:3d}
We repeat the first-order experiment for a translating and pulsating sphere.
We define the centre by $c(t)=(0,0,\tfrac1\pi\sin(2\pi t))$ and the radius by
$R(t)=0.5+0.05\sin(2\pi t)$, such that the velocity is
$\bw=\dot c+\tfrac{\dot R}{R}(x-c)$ with $\dive\bw=3\dot R/R\neq0$.
The background domain is $[-0.6,0.6]^2\times[-1,1]$, with $T=0.75$.
The exact solution is \eqref{eq:exsol} with
$\varphi=\cos(\pi r/(2R(t)))$, which is again transported with the domain; now
$\mathbf f=\pi^{-1}(\grad\bw)^T\grad\varphi\sin(\pi t)\neq0$.
We use $k=1$, the P1 geometry (spatially piecewise linear on a
tetrahedral mesh) and the data (E) and (P). Level $\ell=4$ has $32^3\cdot6$ tetrahedra
and $2.9\cdot10^5$ unknowns per slab. \Cref{tab:3d} shows second order in $\rho$, both at the final time and on the lateral
boundary, and an order approaching two for $\bU$ in $L^2(\Qh)$ for both data, as in two
dimensions.

\begin{table}[htbp]
\centering\small
\caption{Translating and pulsating sphere in 3D, P1 geometry, $k_s=k_t=1$.}\label{tab:3d}
\begin{tabular}{l c r r r r r r}
\toprule
datum & $\ell$ & $\|\rho^e-\rho_h\|_{\Omh(T)}$ & eoc & $\|\bU^e-\bU_h\|_{\Qh}$ & eoc & $\|\rho^e-\rho_h\|_{\dsQ}$ & eoc \\
\midrule
$\rho_D^h=\rho^e$ & 2 & 4.39e-2 &  & 4.71e-2 &  & 4.17e-2 &  \\
 & 3 & 1.30e-2 & 1.76 & 1.46e-2 & 1.69 & 1.34e-2 & 1.64 \\
 & 4 & 2.24e-3 & 2.53 & 3.44e-3 & 2.08 & 3.36e-3 & 1.99 \\
\midrule
$\rho_D^h=0$ & 2 & 6.87e-2 &  & 6.57e-2 &  & 8.66e-2 &  \\
 & 3 & 1.86e-2 & 1.88 & 2.01e-2 & 1.71 & 2.38e-2 & 1.86 \\
 & 4 & 3.81e-3 & 2.29 & 5.23e-3 & 1.94 & 5.99e-3 & 1.99 \\
\bottomrule
\end{tabular}

\end{table}

\subsection{Sound scattering at a moving submarine}\label{sec:num:sub}
\begin{figure}[htbp]
\centering
\includegraphics[width=0.95\textwidth]{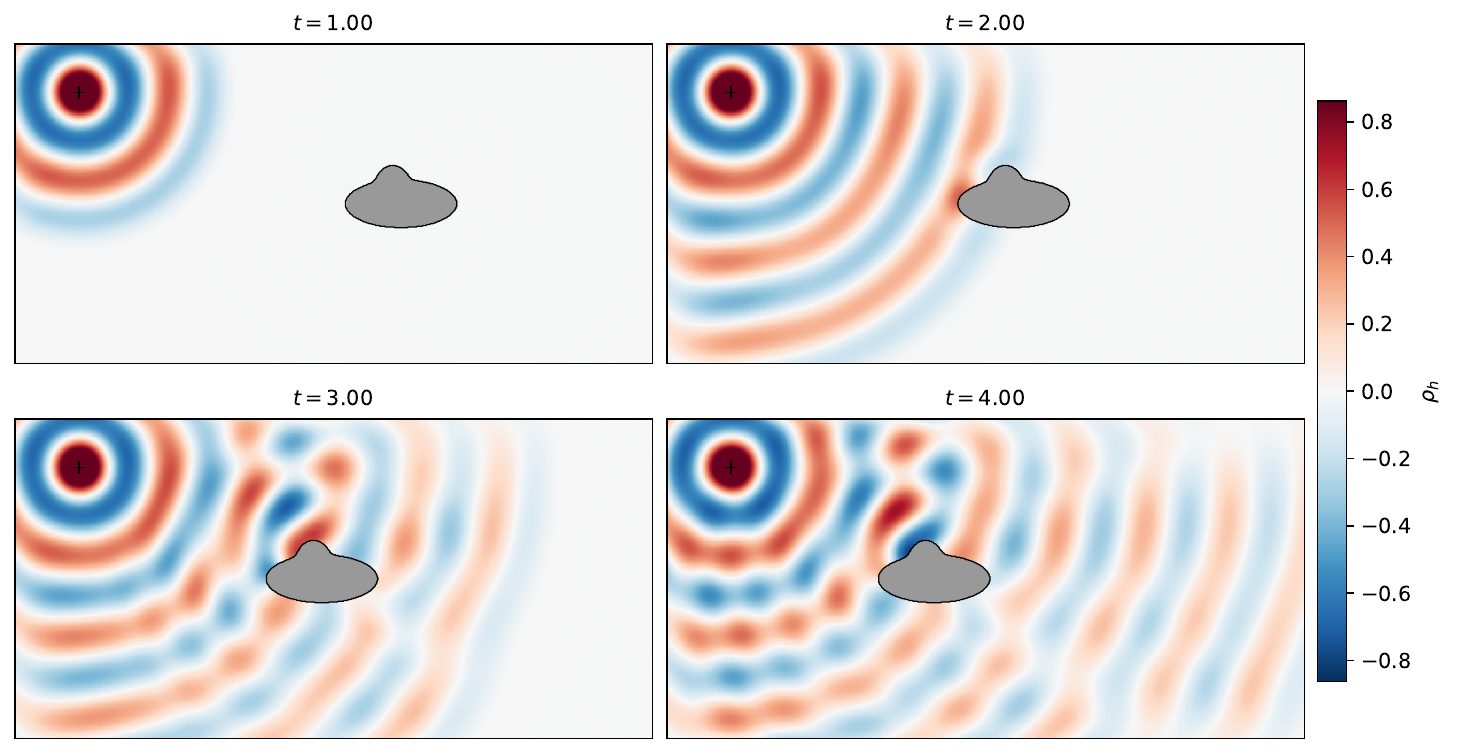}\\[1ex]
\raisebox{-0.5\height}{\includegraphics[height=0.24\textwidth]{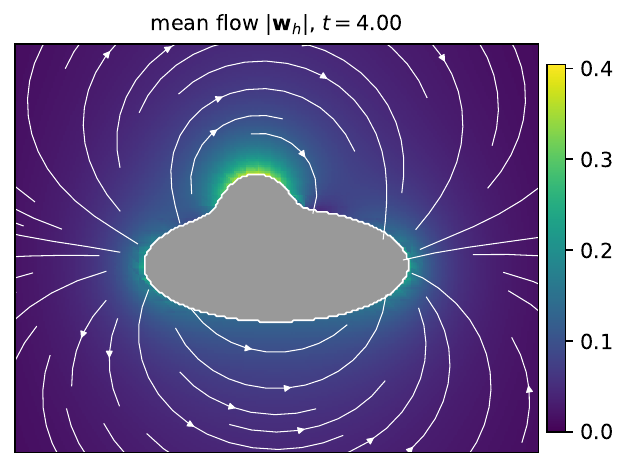}}\hspace{2.5em}
\raisebox{-0.5\height}{\includegraphics[height=0.25\textwidth]{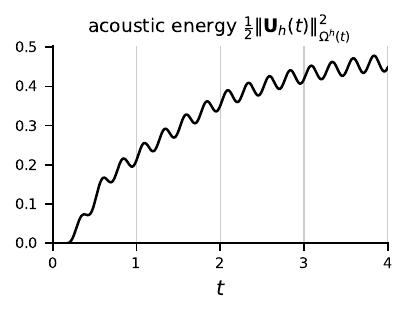}}
\caption{Sound scattering at a moving submarine. Top: density perturbation $\rho_h$ at
four times (the cross marks the source). Bottom left: magnitude
and streamlines of the mean flow $\bw_h=\grad\psi_h$ around the body at $t=4$. Bottom right: acoustic energy
$\tfrac12\|\bU_h(t)\|^2_{\Omh(t)}$ over time.}\label{fig:sub}
\end{figure}

The last example leaves
the realm of manufactured solutions. A rigid, idealised submarine moves through water at
rest in the rectangle $\tilde\Om=[-2,2]\times[-1,1]$, while a monopole source in the
upper left corner emits sound (see \Cref{fig:sub}). The body is the union
of two shape elements, a hull (ellipse with half axes $a=0.35$, $b=0.15$) and a sail
(ellipse with half axes $0.3a$ and $0.8b$, centred at $(-0.15a,0.8b)$ in body coordinates).
Each is given by a level set function, and the two are combined by a smooth minimum
$-\varepsilon\log(e^{-\phi_1/\varepsilon}+e^{-\phi_2/\varepsilon})$ of the exterior
distances, where $\varepsilon=0.02$, so that $\phi$ is smooth and
the isoparametric approach can be used. The body translates with $c(t)=(0.6-0.25\,s(t),0)$,
where $s(t)=t-\tau(1-e^{-t/\tau})$ and $\tau=0.3$, i.e.\ it accelerates smoothly to Mach number
$0.25$ (the sound speed is one) up to $T=4$ and passes below the source.

The medium is at rest far from the body, but the moving hull induces a hydrodynamic
flow. We split the velocity into the mean flow $\bw$ and the acoustic
perturbation $\bu$. Let $\bw=\grad\psi$ denote the potential
flow of the translating body in the tank and $\Gamma_{\mathrm{hull}}(t)$
the boundary of the moving body. The potential satisfies
$-\Delta\psi=0$ in $\Om(t)$, $\partial_n\psi=\bw_{\mathrm{hull}}\cdot\bn$ on
$\Gamma_{\mathrm{hull}}(t)$, $\partial_n\psi=0$ on $\partial\tilde\Om$ and
$\int_{\Om(t)}\psi\,dx=0$,
with $\bw_{\mathrm{hull}}=\dot c$ the rigid body velocity. The hull and tank walls are therefore
material surfaces of $\bw$ and \cref{ass:geom} holds. This potential flow
problem is solved on each time slab by an unfitted space-time CutFEM in the
same space-time spaces.

The acoustic field solves
\eqref{eq:sys} with $\Dt=\partial_t+\bw_h\cdot\grad$, $\bw_h=\grad\psi_h$, and $\bF=(0,g)$,
where $g=20\cos(4\pi t)\exp(-|x-x_s|^2/(0.12)^2)\,\chi(t)$ with $x_s=(-1.6,0.7)$
and a smooth ramp $\chi$ on $[0,0.25]$.
On the hull
we impose the wall condition of \cref{rem:wall} for the total velocity,
$(\bu+\bw_h)\cdot\bn=\bw_{\mathrm{hull}}\cdot\bn$, so that the discretisation error
$(\bw_h-\bw_{\mathrm{hull}})\cdot\bn$ on the hull does not act as an acoustic
source. On $\partial\tilde\Om$ the
absorbing condition $\rho=\bu\cdot\bn$ is imposed
by the same flux construction. We use $k_s=2$, $k_t=1$, a mesh with $16{,}384$ triangles
and $240$ slabs, i.e.\ $2.0\cdot10^5$ unknowns
for $\bU_h$ and $6.6\cdot10^4$ for $\psi_h$ per slab.

The four density snapshots in \cref{fig:sub} show the cylindrical wave spreading
from the source at $t=1$ and reaching the bow at $t=2$. At $t=3$, reflections from the
bow and sail form an interference pattern between the source and the body. By $t=4$,
the diffracted wave fronts extend into the shadow region behind the hull, where the
field is weaker. The mean-flow panel at $t=4$ shows stagnation at the bow and stern,
acceleration over the sail, and a dipole-like return flow in the far field.
The energy $\tfrac12\|\bU_h\|^2$
in the fluid domain (\cref{fig:sub}, bottom right) grows from zero, with an oscillation at twice the
source frequency, and levels off towards a balance between the continuously
emitting source and the energy leaving through the absorbing outer boundary, as
expected from \cref{lem:energy} for the lossless hull condition. The mean flow remains
subsonic, with a maximum speed of $0.41$. No spurious reflections from the
unfitted moving boundary or from the topology changes of the cut configuration are
visible. The unfitted space-time
approach handles the body of arbitrary shape and its motion through the background mesh
without remeshing, and the mean flow is provided by the same approach.

\section{Conclusion}\label{sec:open}
We developed an unfitted space-time finite element method for the first-order
wave system on moving domains. The stability proof combines an exponentially weighted
test function with the Oswald-projected full discrete residual $h\Lh\bU$, which
includes both the material derivative and the spatial coupling. This gives an inf-sup bound
independent of the cut configuration and ensures unique solvability for sufficiently
small $h$. For $\Delta t\simeq h$ and fixed final time, the a priori error in the stability
norm is $O(h^{\min(k_s,k_t)+1/2}+C_Dh^{m-1/2})$, with the second term accounting for
the approximation of the boundary datum.\par

The translating-disc tests show that on the P1 geometry, using the physical datum
on the discrete boundary limits convergence to second order for $k=2$ and $k=3$.
The extended datum and the first-order boundary value correction both give order
$k+1$ in these tests. With isoparametric geometry and the physical datum, order $k+1$
is observed, too. The translating and
pulsating sphere gives approximately second-order convergence for $k=1$ in three
dimensions. The moving-submarine example illustrates reflection and diffraction on
a more complex moving geometry, with the mean flow and the acoustic field computed
on the same background mesh.

Future work might focus on the analysis of the boundary value correction and the
isoparametric formulation. Possible extensions include other Friedrichs systems, such as
Maxwell's equations and linear elasticity in velocity--stress form, as well as
fluid--structure interaction in Eulerian coordinates.

\smallskip
\paragraph*{Funding} EB and FH acknowledge funding by EPSRC, grant EP/X042650/1,
and SF and JR by the German Research Foundation (DFG) under grant 548064929.

\paragraph*{Statement on the use of AI} The method was conceptualised by the authors before AI tools were prevalent.
Later the authors used Anthropic Claude Fable within the analysis and as a coding assistant for the numerical examples.
The resulting material was thoroughly revised by the authors, who take full responsibility.
Finally, the autoformalisation in Lean was executed by Claude Fable, with the authors checking assumptions and theorems to match the statements of the paper.


\begin{thebibliography}{99}
\bibitem{BH} E.~Burman, F.~Heimann, \emph{Higher order unfitted space-time methods for
transport problems}, preprint, arXiv:2509.02253 (2025), to appear in SIAM J.\ Numer.\ Anal.
\bibitem{HLP23} F.~Heimann, C.~Lehrenfeld, J.~Preu\ss, \emph{Geometrically higher order
unfitted space-time methods for PDEs on moving domains}, SIAM J.\ Sci.\ Comput.\ 45 (2023).
\bibitem{HL25} F.~Heimann, C.~Lehrenfeld, \emph{Geometry error analysis of a parametric
mapping for higher order unfitted space-time methods}, IMA J.\ Numer.\ Anal.\ (2025),
drae098.
\bibitem{HLP_IMA} F.~Heimann, C.~Lehrenfeld, J.~Preu\ss, \emph{Discretization error
analysis of a high order unfitted space-time method for moving domain problems},
IMA J.\ Numer.\ Anal., to appear.
\bibitem{Preuss18} J.~Preu\ss, \emph{Higher order unfitted isoparametric space-time FEM on
moving domains}, Master's thesis, University of G\"ottingen, 2018.
\bibitem{BCHLM15} E.~Burman, S.~Claus, P.~Hansbo, M.~G.~Larson, A.~Massing, \emph{CutFEM:
discretizing geometry and partial differential equations}, Int.\ J.\ Numer.\ Methods
Eng.\ 104 (2015).
\bibitem{KarakashianPascal03} O.~A.~Karakashian, F.~Pascal, \emph{A posteriori error
estimates for a discontinuous Galerkin approximation of second-order elliptic problems},
SIAM J.\ Numer.\ Anal.\ 41 (2003).
\bibitem{BHL18} E.~Burman, P.~Hansbo, M.~G.~Larson, \emph{A cut finite element method with
boundary value correction}, Math.\ Comp.\ 87 (2018).
\bibitem{SMSR18} T.~Song, A.~Main, G.~Scovazzi, M.~Ricchiuto, \emph{The shifted boundary
method for hyperbolic systems: embedded domain computations of linear waves and shallow
water flows}, J.\ Comput.\ Phys.\ 369 (2018).
\bibitem{BHL22} E.~Burman, P.~Hansbo, M.~G.~Larson, \emph{Explicit time stepping for the
wave equation using CutFEM with discrete extension}, SIAM J.\ Sci.\ Comput.\ 44 (2022).
\bibitem{SK19} S.~Sticko, G.~Kreiss, \emph{Higher order cut finite elements for the wave
equation}, J.\ Sci.\ Comput.\ 80 (2019).
\bibitem{ngsxfem} C.~Lehrenfeld, F.~Heimann, J.~Preu\ss, H.~von Wahl, \emph{ngsxfem: Add-on
to NGSolve for geometrically unfitted finite element discretizations}, J.\ Open Source
Softw.\ 6 (2021).
\bibitem{Pet91} T.~E.~Peterson, \emph{A note on the convergence of the discontinuous Galerkin
method for a scalar hyperbolic equation}, SIAM J.\ Numer.\ Anal.\ 28 (1991), 133--140.
\bibitem{Bur05} E.~Burman, \emph{A unified analysis for conforming and nonconforming stabilized
finite element methods using interior penalty}, SIAM J.\ Numer.\ Anal.\ 43 (2005), 2012--2033.
\bibitem{EG06} A.~Ern, J.-L.~Guermond, \emph{Discontinuous Galerkin methods for Friedrichs'
systems. I. General theory}, SIAM J.\ Numer.\ Anal.\ 44 (2006), 753--778.
\bibitem{BE07} E.~Burman, A.~Ern, \emph{A continuous finite element method with face penalty
to approximate Friedrichs' systems}, ESAIM Math.\ Model.\ Numer.\ Anal.\ 41 (2007), 55--76.
\bibitem{BEF10} E.~Burman, A.~Ern, M.~A.~Fern\'andez, \emph{Explicit Runge--Kutta schemes and
finite elements with symmetric stabilization for first-order linear PDE systems}, SIAM J.\
Numer.\ Anal.\ 48 (2010), 2019--2042.
\bibitem{CDGQ10} B.~Cockburn, B.~Dong, J.~Guzm\'an, J.~Qian, \emph{Optimal convergence of the
original DG method on special meshes for variable transport velocity}, SIAM J.\ Numer.\ Anal.\
48 (2010), 133--146.
\bibitem{SK16} S.~Sticko, G.~Kreiss, \emph{A stabilized Nitsche cut element method for the wave
equation}, Comput.\ Methods Appl.\ Mech.\ Engrg.\ 309 (2016), 364--387.
\bibitem{SLK20} S.~Sticko, G.~Ludvigsson, G.~Kreiss, \emph{High-order cut finite elements for
the elastic wave equation}, Adv.\ Comput.\ Math.\ 46 (2020), 45.
\bibitem{BDE22} E.~Burman, O.~Duran, A.~Ern, \emph{Unfitted hybrid high-order methods for the
wave equation}, Comput.\ Methods Appl.\ Mech.\ Engrg.\ 389 (2022), 114366.
\bibitem{EMNS20} C.~Engwer, S.~May, A.~N\"u\ss ing, F.~Streitb\"urger, \emph{A stabilized DG cut
cell method for discretizing the linear transport equation}, SIAM J.\ Sci.\ Comput.\ 42 (2020),
A3677--A3703.
\bibitem{FKZ24} P.~Fu, G.~Kreiss, S.~Zahedi, \emph{A bound preserving cut discontinuous Galerkin
method for one dimensional hyperbolic conservation laws}, ESAIM M2AN 58 (2024), 1651--1680.
\bibitem{BEGM26} G.~Birke, C.~Engwer, J.~Giesselmann, S.~May, \emph{Error analysis of a
first-order DoD cut cell method for 2D unsteady advection}, J.\ Sci.\ Comput.\ 106 (2026), 1.
\bibitem{LO19} C.~Lehrenfeld, M.~A.~Olshanskii, \emph{An Eulerian finite element method for PDEs
in time-dependent domains}, ESAIM Math.\ Model.\ Numer.\ Anal.\ 53 (2019), 585--614.
\bibitem{LL22} Y.~Lou, C.~Lehrenfeld, \emph{Isoparametric unfitted BDF--finite element method
for PDEs on evolving domains}, SIAM J.\ Numer.\ Anal.\ 60 (2022), 2069--2098.
\bibitem{vWRL22} H.~von Wahl, T.~Richter, C.~Lehrenfeld, \emph{An unfitted Eulerian finite
element method for the time-dependent Stokes problem on moving domains}, IMA J.\ Numer.\
Anal.\ 42 (2022), 2505--2544.
\bibitem{BFM22} E.~Burman, S.~Frei, A.~Massing, \emph{Eulerian time-stepping schemes for the
non-stationary Stokes equations on time-dependent domains}, Numer.\ Math.\ 150 (2022),
423--478.
\bibitem{vWR23} H.~von Wahl, T.~Richter, \emph{Error analysis for a parabolic PDE model problem
on a coupled moving domain in a fully Eulerian framework}, SIAM J.\ Numer.\ Anal.\ 61 (2023),
286--314.
\bibitem{HLZ16} P.~Hansbo, M.~G.~Larson, S.~Zahedi, \emph{A cut finite element method for
coupled bulk-surface problems on time-dependent domains}, Comput.\ Methods Appl.\ Mech.\
Engrg.\ 307 (2016), 96--116.
\bibitem{Zahedi17} S.~Zahedi, \emph{A space-time cut finite element method with quadrature in
time}, in: Geometrically Unfitted Finite Element Methods and Applications, Lect.\ Notes
Comput.\ Sci.\ Eng.\ 121, Springer, 2017, 281--306.
\bibitem{BDV23} S.~Badia, H.~Dilip, F.~Verdugo, \emph{Space-time unfitted finite element methods
for time-dependent problems on moving domains}, Comput.\ Math.\ Appl.\ 135 (2023), 60--76.
\bibitem{AB22} M.~Anselmann, M.~Bause, \emph{Cut finite element methods and ghost stabilization
techniques for space-time discretizations of the Navier--Stokes equations}, Int.\ J.\ Numer.\
Methods Fluids 94 (2022), 775--802.
\bibitem{MZ24} S.~Myrb\"ack, S.~Zahedi, \emph{A high-order conservative cut finite element method
for problems in time-dependent domains}, Comput.\ Methods Appl.\ Mech.\ Engrg.\ 431 (2024),
117245.
\bibitem{OR14} M.~A.~Olshanskii, A.~Reusken, \emph{Error analysis of a space-time finite element
method for solving PDEs on evolving surfaces}, SIAM J.\ Numer.\ Anal.\ 52 (2014), 2092--2120.
\bibitem{Burman10} E.~Burman, \emph{Ghost penalty}, C.\ R.\ Math.\ Acad.\ Sci.\ Paris 348 (2010),
1217--1220.
\bibitem{BHLZ25} E.~Burman, P.~Hansbo, M.~G.~Larson, S.~Zahedi, \emph{Cut finite element
methods}, Acta Numer.\ 34 (2025), 1--121.
\bibitem{Hirt74} C.~W.~Hirt, A.~A.~Amsden, J.~L.~Cook, \emph{An arbitrary Lagrangian--Eulerian
computing method for all flow speeds}, J.\ Comput.\ Phys.\ 14 (1974), 227--253.
\bibitem{TBL92} T.~E.~Tezduyar, M.~Behr, J.~Liou, \emph{A new strategy for finite element
computations involving moving boundaries and interfaces---the deforming-spatial-domain/space-time
procedure: I.\ The concept and the preliminary numerical tests}, Comput.\ Methods Appl.\ Mech.\
Engrg.\ 94 (1992), 339--351.
\bibitem{BKN13} A.~Bonito, I.~Kyza, R.~H.~Nochetto, \emph{Time-discrete higher-order ALE
formulations: stability}, SIAM J.\ Numer.\ Anal.\ 51 (2013), 577--604.
\bibitem{MS18} A.~Main, G.~Scovazzi, \emph{The shifted boundary method for embedded domain
computations. Part I: Poisson and Stokes problems}, J.\ Comput.\ Phys.\ 372 (2018), 972--995.
\bibitem{BVM18} S.~Badia, F.~Verdugo, A.~F.~Mart\'in, \emph{The aggregated unfitted finite
element method for elliptic problems}, Comput.\ Methods Appl.\ Mech.\ Engrg.\ 336 (2018),
533--553.
\bibitem{BNV22} S.~Badia, E.~Neiva, F.~Verdugo, \emph{Linking ghost penalty and aggregated
unfitted methods}, Comput.\ Methods Appl.\ Mech.\ Engrg.\ 388 (2022), 114232.
\bibitem{stein1970singular} E.~M.~Stein, \emph{Singular integrals and differentiability properties of functions}, Princeton University Press, Princeton, 1970.
\bibitem{Dunne2006} T.~Dunne, \emph{An Eulerian approach to fluid--structure interaction
and goal-oriented mesh adaptation}, Internat. J. Numer. Methods Fluids 51 (2006), 1017--1039.
\bibitem{BurmanFernandezFrei2020} E.~Burman, M.~A.~Fern\'andez, S.~Frei,
\emph{A Nitsche-based formulation for fluid-structure interactions with contact},
ESAIM Math. Model. Numer. Anal. 54 (2020), 531--564.
\bibitem{FreiKnokeSteinbachWenskeWick2026} S.~Frei, T.~Knoke, M.~C.~Steinbach,
A.-K.~Wenske, T.~Wick, \emph{Numerical analysis of a cut finite element approach for
fully Eulerian fluid-structure interaction with fixed interface},
to appear in SIAM J. Numer. Anal. (2026).
\bibitem{BrambleDupontThomee1972} J.~H.~Bramble, T.~Dupont, V.~Thom\'ee,
\emph{Projection methods for Dirichlet's problem in approximating polygonal domains
with boundary-value corrections}, Math. Comp. 26 (1972), 869--879.
\end{thebibliography}
\end{document}